\documentclass[pdflatex,sn-mathphys-num]{sn-jnl}
\usepackage{amsmath,amssymb}
\usepackage{graphicx}
\usepackage{mathtools}
\usepackage{booktabs}
\usepackage{array}
\numberwithin{equation}{section}
\usepackage{preprint-notation}
\usepackage{xcolor}
\usepackage{enumitem}
\newlist{parts}{enumerate}{1}
\setlist[parts]{label=(\alph*), leftmargin=*, topsep=\medskipamount, itemsep=4pt,
  parsep=0pt, font=\upshape}
\newcolumntype{L}[1]{>{\raggedright\arraybackslash}p{#1}}

\newcommand{\ta}{\widetilde{a}}
\newcommand{\Fp}{\mcF_h^{p}}
\graphicspath{{figures/}}

\theoremstyle{thmstyleone}
\newtheorem{thm}{Theorem}[section]
\newtheorem{lem}[thm]{Lemma}
\newtheorem{prop}[thm]{Proposition}
\newtheorem{cor}[thm]{Corollary}
\theoremstyle{thmstyletwo}
\newtheorem{rem}[thm]{Remark}
\newtheorem*{proofidea}{Outline of the proof}
\theoremstyle{thmstylethree}
\newtheorem{example}[thm]{Example}
\newtheorem{assumption}{Assumption}
\newtheorem*{assumption*}{Assumption}

\newtheorem{assumptionprime}{Assumption}

\newtheorem{defn}[thm]{Definition}

\newtheorem{problem}{Problem}

\providecommand{\doi}[1]{DOI~#1}
\begin{document}

\title{Inf-sup Stability of Extended Cut Taylor--Hood Elements}
 
\author[1]{\fnm{Erik} \sur{Burman}}
\author*[2]{\fnm{Anita} \sur{Hansbo}}\email{anita.hansbo@mac.com}
\author[3]{\fnm{Peter} \sur{Hansbo}}
\author[4]{\fnm{Mats G.} \sur{Larson}}

\affil[1]{\itshape \orgdiv{Department of Mathematics}, \orgname{University College London},
  \orgaddress{\city{London}, \postcode{WC1E 6BT}, \country{United Kingdom}}}
\affil*[2]{\itshape \orgaddress{\city{Stockholm}, \country{Sweden}}}
\affil[3]{\itshape \orgdiv{Department of Mechanical Engineering}, \orgname{J\"onk\"oping University},
  \orgaddress{\city{J\"onk\"oping}, \postcode{551 11}, \country{Sweden}}}
\affil[4]{\itshape \orgdiv{Department of Mathematics and Mathematical Statistics},
  \orgname{Ume\aa{} University}, \orgaddress{\city{Ume\aa}, \postcode{901 87}, \country{Sweden}}}

\abstract{We analyse Taylor--Hood elements $P_{k+1}$--$P_k$ for the Stokes equations on
unfitted meshes, with the Dirichlet condition imposed by Nitsche's method. To obtain
robustness for cut elements without adding stabilization to the forms, the degrees of freedom
of cut elements with only a small part in the domain are constrained by extension from nearby
elements. We prove inf-sup stability, independent of how the boundary cuts the mesh, and
construct a Fortin operator; optimal order error estimates follow. The proof rests on three
conditions on the spaces: the extension is local and bounded, the extension of the pressure is
stable in the $H^1$ seminorm, and a local inf-sup condition holds on patches of elements. We
analyse the interplay between the domain, the mesh and the method for the stability of the
extension, and verify all three conditions for two concrete pairs, one bubble-free for
$P_2$--$P_1$ and one with element bubbles for every $k \geq 1$. On quasi-uniform meshes
the condition number is of the same order in the mesh size as on a fitted mesh.
Numerical examples are provided.}



\maketitle

\section{Introduction}

In this paper we study Taylor--Hood approximations of the Stokes equations on a Lipschitz
domain $\Omega$, on a shape-regular mesh not fitted to the boundary, with Dirichlet boundary conditions
enforced by Nitsche's method (Section~\ref{sec:problem}).
On an unfitted mesh the method must be modified near the boundary so
that coercivity and the condition number do not deteriorate for
elements with only a small fraction of their volume inside $\Omega$. One may modify the form
by ghost penalty terms on the faces of the cut elements, or constrain the discrete spaces by
aggregation or extension. We do the latter: the velocity and pressure spaces of type
$P_{k+1}$--$P_k$ are constrained by extension from the interior, constrained nodes reading their
values from free (non-constrained) elements nearby (Sections~\ref{sec:constrained} and~\ref{sec:spaces}). The question is under what conditions an extension
method of this type, without stabilizing modifications of the forms, satisfies the inf-sup condition.
To our knowledge it is open, and it is the subject of this paper.

\emph{Inf-sup stability.} In Section~\ref{sec:infsup} we prove inf-sup stability (Theorem~\ref{thm:fortinM} and
Corollary~\ref{thm:mainpatch}), independent of how the boundary cuts the mesh, for 
constrained Taylor--Hood pairs, possibly enriched by element bubbles. The result hinges on three assumptions: a reading map condition, a condition that makes the extension of the pressure stable in the $H^1$ seminorm, and a local kernel condition on the velocity--pressure pair. The proof follows Stenberg's macroelement
technique \cite{Ste84,Ste90}, with the compactness argument for the local constant replaced by
the quantitative local kernel condition, and gives a Fortin operator by a formula whose only
global step is one symmetric positive definite pressure problem. Optimal order
error estimates follow (Theorem~\ref{thm:main-convergence}). This part of the theory holds on shape-regular meshes, graded ones included. The stability is needed only for the pressure; for the velocity it is replaced by the requirement that the mesh resolves the
boundary. On quasi-uniform meshes the condition number is $O(h_{\max}^{-2})$ as on a
fitted mesh (Theorem~\ref{thm:condition}).

\emph{Stability of the extension.} We prove the stability of the extension in the $H^1$ seminorm under an assumption that we call the chain condition (Assumption~\ref{ass:chain} and Lemma~\ref{lem:extstab}): for every constrained element, the elements from which
its nodal values are read are joined by a chain of free elements of bounded length. Similar conditions, with consecutive elements sharing a face, are assumed in Assumption~2 of \cite{GO18} and Assumption~A3 of \cite{BHL26}; here consecutive elements share a vertex.
 We prove that the chain condition holds on fine quasi-uniform non-obtuse meshes when $\Omega$ satisfies an interior ball condition (Theorem~\ref{thm:nodetached}) and give examples showing when the stability may fail. By modifying the set of constrained elements we obtain the chain condition on any Lipschitz domain, at the price of an extra parameter (Corollary~\ref{cor:depthN}), and we discuss how this parameter can be chosen in practice.

\emph{Two concrete inf-sup stable methods.} To show that the three assumptions of Section~\ref{sec:infsup} can be met, we define two concrete methods in Section~\ref{sec:twospaces}.
Method (B), for $P_{k+1}$--$P_k$, $k \geq 1$, reads the velocity from the nearest free
element and adds element bubbles around the reading elements. Method (V), a bubble-free subspace of
the Taylor--Hood pair $P_2$--$P_1$, reads the velocity at a constrained node from a least-squares
fit to its values at the vertices of nearby free elements. We verify the reading map and local
kernel conditions for them on fine quasi-uniform meshes (Lemmas~\ref{lem:readingmap}
and~\ref{lem:localkernel}). Together with sufficient conditions for the chain condition,
this gives methods (B) and (V) a Fortin operator and optimal order error estimates
(Theorem~\ref{cor:methods}).

\emph{Numerical experiments.} In the computations of Section~\ref{sec:numerics}, methods (B)
and (V) converged at the optimal rate in two and three dimensions, and the inf-sup constant
and the condition number stayed bounded as a square was moved through the mesh.
On meshes where the extension was not stable in the $H^1$ seminorm, the inf-sup constant was unaffected and the errors converged at the same rate. Whether a chain condition is necessary for inf-sup stability, or only for its proof, is thus open, for extension methods (B) and (V) as for the ghost penalty method of \cite{GO18}. Finally, we tested method (B) numerically, with and without the bubbles, on adaptively refined meshes. The constants of Assumptions~\ref{ass:local}--\ref{ass:localkernel}, computed on each mesh, did not grow, and the torques on a rotating gear with and without the bubbles agreed to four digits on the finer meshes.

\emph{Related work.} The finite element theory for Stokes on fitted meshes is well developed. For the Taylor--Hood pair, the inf-sup condition is proved in \cite{BP79,Ver84} in two dimensions; for general degrees in two and three dimensions, see \cite{BBF08}. Fortin operators
\cite{For77} are given by explicit local formulas for $P_2$--$P_1$ and $P_3$--$P_2$ in two dimensions in \cite{Fal08}
and, for the lowest order, in all dimensions in \cite{DST22}.

On unfitted meshes, ghost penalty modifies the forms in order to obtain cut-robust methods. It was introduced for elliptic problems in \cite{Bur10,BH12}. For Stokes both the velocity and
the pressure are penalized: in \cite{MLLR14} for stabilized low-order pairs, and for pairs that
are inf-sup stable away from the boundary, for any such pair in \cite{BH14} and for six
classical pairs, generalized Taylor--Hood among them, in \cite{GO18}. In all three the inf-sup
condition holds for the forms with the penalties added; for the stable pairs the penalty on the
pressure carries the stability up to the boundary. The divergence-free cut method of \cite{BHL24a} integrates the divergence term over the
whole cut elements, so that the pressure needs no penalty; a higher-order version, with the error analysis in two dimensions, is given in
\cite{NOvW25}.

Aggregation and extension make the method cut-robust by constraining the spaces. For elliptic problems, without stabilizing modifications of the forms, small cut elements are merged with a neighbouring
element in \cite{JL13} for discontinuous finite element spaces; for continuous spaces,
aggregation with extension is introduced in \cite{BVM18}, and discrete extension is analysed in
\cite{BHL22} and, for trimmed spline spaces, in \cite{BHLL23}. The approaches are related: in
\cite{BNV22} and \cite{BHL26} ghost penalties are designed whose limit for a large penalty
parameter is the aggregated and the extended space, respectively.
For Stokes, constrained spaces are combined with modified forms. In \cite{BMV18}, velocities
$Q_q$ and discontinuous pressures $P_{q-1}$, $q \geq 2$, are aggregated on quadrilateral and
hexahedral meshes, with pressure jump stabilization; for isogeometric discretizations on
trimmed domains, \cite{Pup25} observes inf-sup stability numerically.

\section{Nitsche's method for the Stokes equations}\label{sec:problem}

In this section we state the method and the assumptions made throughout.
The Stokes problem is to find a velocity $u$ and a pressure $p$ with mean value zero such that
\begin{equation}\label{eq:stokes}
-\Delta u + \nabla p = f, \quad \nabla \cdot u = 0 \quad \text{in } \Omega, \qquad
u = g \quad \text{on } \partial\Omega ,
\end{equation}
where $f \in [L^2(\Omega)]^d$ and $g \in [H^{1/2}(\partial \Omega)]^d$ with
$\int_{\partial \Omega} g \cdot n \, ds = 0$.

We discretize \eqref{eq:stokes} on a background mesh. The method is to find
$(u_h,p_h) \in W_h \times Q_h^E$, the spaces to be defined
in Section~\ref{sec:spaces}, such that
\begin{equation}\label{eq:fem}
\begin{aligned}
a_h(u_h,v) + b(v,p_h) &= (f,v)_\Omega + \gamma (h^{-1} g,v)_{\partial \Omega} - (g,\nabla_n v)_{\partial \Omega}, && v \in W_h, \\
b(u_h,q) &= (g \cdot n, q)_{\partial \Omega}, && q \in Q_h^E,
\end{aligned}
\end{equation}
where $(\cdot,\cdot)_D$ and $\| \cdot \|_D$ are the inner product and norm of $L^2(D)$,
$\nabla_n v = n \cdot \nabla v$ with $n$ the outward unit normal to $\Omega$, $b(v,q) = (v, \nabla q)_\Omega$ and
\begin{equation}\label{eq:ah}
a_h(v,w) = (\nabla v, \nabla w)_\Omega - (\nabla_n v, w)_{\partial \Omega} - (v, \nabla_n w)_{\partial \Omega} + \gamma (h^{-1} v,w)_{\partial \Omega} .
\end{equation}
Here $\gamma > 0$ is a penalty parameter. We assume the following throughout.

\begin{description}
\item[{\bf Domain.}] $\Omega \subset \IR^d$, $d \in \{2,3\}$, is a bounded, connected Lipschitz domain.
\item[{\bf Background mesh.}] The \emph{background mesh} $\widetilde{\mcT}_h$ is a conforming,
\emph{shape-regular} partition into simplices $T$ of a box
$\widetilde{\Omega}_h \supset \overline{\Omega}$; every element contains a
ball of radius $h_T / \sigma$ with $h_T = \operatorname{diam} T$, and
$h(x) = \max_{T \ni x} h_T$.
\item[{\bf Exact integration.}] All integrals over $\Omega$, over the parts $T \cap \Omega$ of
the elements, and over $\partial \Omega$ are evaluated exactly.
\item[{\bf Penalty.}] $\gamma \geq 2 C_I$, where $C_I$ is the constant of the trace inequality
\eqref{eq:CNbound} in Lemma~\ref{lem:trace}; this makes $a_h$ coercive
(Proposition~\ref{prop:discrete}).
\end{description}

\noindent The error from replacing a curved domain by a polygon or
polyhedron is not analysed here; see \cite{BHLZ25} and the references therein.

Generic constants $C$ may differ between occurrences. They may depend on $d$, the
polynomial degrees, $\sigma$, $\Omega$, $\gamma$ and the threshold $\theta$ of
Definition~\ref{def:free} below, and on the constants of the assumptions
that a result invokes, but never on $h$ or on the position of $\partial\Omega$ relative
to the mesh.

\section{Extension operators and constrained spaces}\label{sec:constrained}

In this section we define the constrained spaces and prove an interpolation estimate
(Lemma~\ref{lem:Ehinterpol} below) and the stability of the extension (Lemma~\ref{lem:extstab} below).

Let $\mcT_h = \{ T \in \widetilde{\mcT}_h : T \cap \Omega \neq \emptyset \}$ be the \emph{active
mesh}, $\Omega_h = \bigcup_{T \in \mcT_h} T$ and $h_{\max} = \max_{T \in \mcT_h} h_T$. An element $T \in \mcT_h$ is \emph{cut} if
$\partial\Omega \cap \operatorname{int} T \neq \emptyset$ and \emph{uncut} otherwise.

$P_m(D)$ denotes the polynomials of degree at most
$m$ on $D$, $P_m = P_m(\IR^d)$ and $V_{h,m}$  the continuous piecewise polynomials of degree $m \geq 1$ on $\mcT_h$,
$\{ \psi_i \}$ its nodal basis with nodes $x_i$, and $\mcT_{h,i} = \{ T \in \mcT_h : x_i \in T \}$. 

 The following definitions and Assumption~\ref{ass:local} make precise how the nodes of elements
with a small part of their volume in $\Omega$ are constrained by reading their values from free
elements nearby. 

\begin{defn}[{\bf Free and constrained elements and nodes}]\label{def:free}
Let $\theta \in (0, 1]$. An element $T \in \mcT_h$ is \emph{$\theta$-fat} if
$|T \cap \Omega| \geq \theta |T|$ and \emph{$\theta$-lean} otherwise. The \emph{constrained} elements form a set
$\mcE_h \subset \mcT_h$ that contains every $\theta$-lean element; the others,
$\mcF_h = \mcT_h \setminus \mcE_h$, are \emph{free}. Let $\Omega_h^{\mcF} = \bigcup_{T \in \mcF_h} T$.
A node is \emph{free} if
$\mcT_{h,i}$ contains a free element and \emph{constrained} otherwise. 
\end{defn}

\begin{defn}[{\bf Reading map and extension operator}]\label{def:Eh}
A
\emph{reading map} assigns to every constrained node $x_i$ a \emph{reading set}
$\mcP_i \subset \mcF_h$ of \emph{reading elements} and a linear \emph{reading functional} $\ell_i$ on
$V_{h,m}|_{\Omega_h^{\mcF}}$ that depends only on the polynomials $v|_M$, $M \in \mcP_i$, and reproduces $P_m$:
\begin{equation*}
\ell_i(v) = \ell_i(w) \ \text{ whenever } v|_M = w|_M \text{ for all } M \in \mcP_i,
\qquad \ell_i(p) = p(x_i), \quad p \in P_m .
\end{equation*}
The extension operator
$E_h : V_{h,m}|_{\Omega_h^{\mcF}} \to V_{h,m}$ is defined by
\begin{equation}\label{eq:Eh-def}
(E_h v)(x_i) =
\begin{cases}
v(x_i) & \text{if $x_i$ is free}, \\
\ell_i(v) & \text{if $x_i$ is constrained}.
\end{cases}
\end{equation}
The \emph{constrained space} is $V_{h,m}^E = E_h \big( V_{h,m}|_{\Omega_h^{\mcF}} \big)$.
\end{defn}

\begin{assumption}[{\bf Reading map condition}]\label{ass:local}
For the reading map of the space there are constants $C_A \geq 1$ and $C_U \geq 1$ such that
for every constrained node $x_i$ and every $M \in \mcP_i$
\begin{equation}\label{eq:anchorinterior}
\operatorname{dist}(x_i, M) \leq C_A h_{M}, \qquad
C_A^{-1} h_T \leq h_{M} \leq C_A h_T \ \text{ for } T \in \mcT_{h,i} ,
\end{equation}
and $| \ell_i(v) | \leq C_U \max_{M \in \mcP_i} \| v \|_{L^\infty(M)}$ for
$v \in V_{h,m}|_{\Omega_h^{\mcF}}$.
\end{assumption}

\noindent For example, the nodal value at $x_i$ may be read from one free element $M$
nearby: $\mcP_i = \{M\}$, and $\ell_i(v)$ is the value at $x_i$ of the polynomial $v|_M$.
Then \eqref{eq:anchorinterior} says that $M$ must lie within $C_A h_M$ of $x_i$ and have a size
comparable to that of the elements containing $x_i$; since a polynomial of degree $m$ is
bounded within that distance of $M$ by a multiple of its maximum on $M$, the bound on
$\ell_i$ holds with $C_U$ depending only on $C_A$, $m$ and $\sigma$.

The extension operator of \cite{BHL22}, with the weights chosen so that the nodal average at
a free node uses only free elements, may be defined by a reading map in the sense of Definition~\ref{def:Eh}
satisfying Assumption~\ref{ass:local} on quasi-uniform meshes. So may that of the aggregated
finite element method for elliptic problems \cite{BVM18}, which reads the nodal value at every
constrained node from the root cell of its aggregate.

We now turn to the approximation properties of an interpolant on the constrained space
$V_{h,m}^E$ of Definition~\ref{def:Eh}. A function $v \in H^s(\Omega)$ in a norm over a set not contained in $\Omega$ stands
for its Stein extension $E^{\mathrm{S}} v \in H^s(\IR^d)$ \cite[Chapter~VI]{Ste70}.
Let $\pi_h^{\mathrm{C}}$ be the Cl\'ement interpolation operator of degree $m$ on
$\widetilde{\mcT}_h$ \cite{Cle75}, whose value at a node is that of the $L^2$ projection onto
$P_m$ over the union of the elements containing the node, and $\pi_h v = \big( \pi_h^{\mathrm{C}} ( (E^{\mathrm{S}} v)|_{\widetilde\Omega_h} ) \big)|_{\Omega_h}$ for $v \in L^2(\Omega)$. The interpolant
onto the constrained space is, as in \cite{BHL22},
\begin{equation}
\pi_h^E : L^2(\Omega) \ni v \mapsto E_h \big( (\pi_h v)|_{\Omega_h^{\mcF}} \big) \in V_{h,m}^E .
\end{equation}

\begin{lem}[{\bf Interpolation on the constrained space}]\label{lem:Ehinterpol}
Assume~\ref{ass:local}. There is a constant $c$ such that, with $O_T$ the ball of radius
$c h_T$ about the barycentre of $T$, for every $T \in \mcT_h$
\begin{equation}\label{eq:Eh-interpol-loc}
\| \nabla^j ( v - \pi_h^E v ) \|_T \leq C h_T^{s-j} | v |_{H^s(O_T)}, \qquad v \in H^s(\Omega),
\end{equation}
for integers $0 \leq j \leq s \leq m+1$, and
\begin{equation}\label{eq:Eh-interpol}
h_T^{-1} \| v - \pi_h^E v \|_T + \| \nabla ( v - \pi_h^E v ) \|_T \leq C \bigl( \| \nabla v \|_T
+ h_T^{-d/2} \| \nabla v \|_{L^1(O_T)} \bigr), \quad v \in H^1(\Omega).
\end{equation}
\end{lem}

\begin{rem}[{\bf Graded meshes}]\label{rem:graded}
The $L^1$ norm in \eqref{eq:Eh-interpol} permits summation over $T$ on a mesh that
is only shape-regular: the balls $O_T$ have bounded overlap only when $c$ is small relative to
the grading of the mesh; on a mesh graded towards a point, the point can lie in $O_T$ for
elements of every size, so that $\sum_{T \in \mcT_h} \| \nabla v \|^2_{O_T}$ is not bounded by
$C \| v \|^2_{H^1(\Omega)}$ uniformly in the mesh, whereas, by the Hardy--Littlewood maximal
theorem \cite[Chapter~I]{Ste70},
\begin{equation}\label{eq:maximal}
\sum_{T \in \mcT_h} h_T^{-d} \| \nabla v \|^2_{L^1(O_T)} \leq C \| v \|^2_{H^1(\Omega)} ,
\qquad v \in H^1(\Omega) .
\end{equation}
Lemma~\ref{lem:Ehinterpol} through Theorem~\ref{thm:main-convergence} are thereby available on graded meshes. \end{rem}

In the proof of Lemma~\ref{lem:Ehinterpol} and below we use three standard consequences of shape regularity. For $T \in \widetilde{\mcT}_h$, a
fixed degree $m$ and $p \in P_m(T)$, with $p^e$ its extension to $\IR^d$ as a polynomial and
the sums running over the Lagrange nodes $x$ of $P_m(T)$,
\begin{align}
\label{eq:S1}
C^{-1} \| p \|_T \leq h_T^{d/2} \Big( \sum_x |p(x)|^2 \Big)^{1/2} &\leq C \| p \|_T ,
\qquad \| \nabla p \|_T \leq C h_T^{-1} \| p \|_T , \\
\label{eq:S2}
\sup \{ |p^e(x)| : \operatorname{dist}(x, T) \leq R h_T \} &\leq C(R) \, h_T^{-d/2} \| p \|_T ,
\qquad R \geq 0 ,
\end{align}
by scaling, and, comparing volumes,
\begin{equation}\label{eq:S3}
\# \{ T' \in \widetilde{\mcT}_h : \operatorname{dist}(T', T) \leq R h_T, \ h_{T'} \geq c h_T \}
\leq C(R, c) .
\end{equation}

On a quasi-uniform mesh, \eqref{eq:S3} gives moreover that
\begin{equation}\label{eq:S4}
\# \{ T \in \mcT_h : T \cap S \neq \emptyset \} \leq C(R), \qquad S \subset \IR^d, \
\operatorname{diam} S \leq R h_{\max} ,
\end{equation}
and that for connected $S \subset \Omega_h$ these elements form a connected family under intersection, so that,
the mesh being conforming, any two of them are joined by a chain among them, consecutive
elements sharing a vertex.

\begin{proof}[Proof of Lemma~\ref{lem:Ehinterpol}]
For $u \in L^2(\widetilde\Omega_h)$ let
$\Pi u = E_h \big( (\pi_h^{\mathrm{C}} u)|_{\Omega_h^{\mcF}} \big)$, so that
$\pi_h^E v = \Pi u$ with $u = E^{\mathrm{S}} v$, the function in the norms of the lemma by the convention
above. Both estimates follow from two properties of the
linear operator $\Pi$: $\Pi q = q$ on $\Omega_h$ for $q \in P_m$, since
$\pi_h^{\mathrm{C}} q = q$ and $\ell_i(q) = q(x_i)$ by Definition~\ref{def:Eh}, and the
$L^1$ stability \eqref{eq:Ehinterpol-stab} below.

For \eqref{eq:Ehinterpol-stab}, let $z$ be a node of an element $M \in \widetilde{\mcT}_h$ and
$\omega_z$ the union of the elements containing $z$. Then
$(\pi_h^{\mathrm{C}} u)(z) = (u, g_z)_{\omega_z}$, where $g_z \in P_m$ and
$(q, g_z)_{\omega_z} = q(z)$ for $q \in P_m$. Since $\| g_z \|^2_{\omega_z} = g_z(z)$ and
$\omega_z$ lies within $C h_M$ of $M$ by shape regularity, \eqref{eq:S2} gives
$\sup_{\omega_z} | g_z | \leq C h_M^{-d}$, and hence
\begin{equation}\label{eq:Ehinterpol-node}
| (\pi_h^{\mathrm{C}} u)(z) | \leq C h_M^{-d} \| u \|_{L^1(\omega_z)} .
\end{equation}
By \eqref{eq:anchorinterior}, and since elements sharing a vertex have comparable diameters, $c$
may be chosen, depending only on $C_A$ and $\sigma$, such that $O_T$ contains $\omega_z$ for
every node $z$ of $T$ and of every $M \in \mcP_i$, $x_i$ a constrained node of $T$. For a free
node $x_i$ of $T$, $(\Pi u)(x_i) = (\pi_h^{\mathrm{C}} u)(x_i)$ is bounded by
\eqref{eq:Ehinterpol-node} with $M = T$. For a constrained node $x_i$, Assumption~\ref{ass:local},
\eqref{eq:S1}--\eqref{eq:S2} on $M$ and \eqref{eq:Ehinterpol-node} give
$| (\Pi u)(x_i) | = | \ell_i(\pi_h^{\mathrm{C}} u) |
\leq C \max_{M \in \mcP_i} \max_{z \in M} h_M^{-d} \| u \|_{L^1(\omega_z)}$, with
$h_M \geq C_A^{-1} h_T$. Thus $| (\Pi u)(x_i) | \leq C h_T^{-d} \| u \|_{L^1(O_T)}$, and
\eqref{eq:S1} on $T$ and the Cauchy--Schwarz inequality give
\begin{equation}\label{eq:Ehinterpol-stab}
\| \nabla^l \Pi u \|_T \leq C h_T^{-l - d/2} \| u \|_{L^1(O_T)} \leq C h_T^{-l} \| u \|_{O_T} ,
\qquad l \geq 0 .
\end{equation}

For \eqref{eq:Eh-interpol-loc}, let $q \in P_{s-1}$ ($q = 0$ if $s = 0$) be the averaged Taylor
polynomial of $u$ over $O_T$, so that, by the Bramble--Hilbert lemma on $O_T$,
$| u - q |_{H^l(O_T)} \leq C h_T^{s-l} | u |_{H^s(O_T)}$ for $0 \leq l \leq s$. Since
$P_{s-1} \subset P_m$, $u - \Pi u = (u - q) - \Pi (u - q)$ on $T \subset O_T$, and
\eqref{eq:Ehinterpol-stab} gives
\begin{equation*}
\| \nabla^j ( u - \Pi u ) \|_T \leq | u - q |_{H^j(O_T)} + C h_T^{-j} \| u - q \|_{O_T}
\leq C h_T^{s-j} | u |_{H^s(O_T)} ,
\end{equation*}
which is \eqref{eq:Eh-interpol-loc}.

For \eqref{eq:Eh-interpol}, let $\bar u$ and $\bar u_B$ be the means of $u$ over $T$ and
$O_T$. By Poincar\'e's inequality on the convex sets $T$ and $O_T$, in $L^2$ and $L^1$,
$\| u - \bar u \|_T \leq C h_T \| \nabla u \|_T$ and
$\| u - \bar u_B \|_{L^1(O_T)} \leq C h_T \| \nabla u \|_{L^1(O_T)}$; as
$| \bar u_B - \bar u | \leq |T|^{-1} \| u - \bar u_B \|_{L^1(T)}$ and $|O_T| \leq C |T|$, also
$\| u - \bar u \|_{L^1(O_T)} \leq C h_T \| \nabla u \|_{L^1(O_T)}$. Writing
$u - \Pi u = (u - \bar u) - \Pi (u - \bar u)$ on $T$ and using the first bound in
\eqref{eq:Ehinterpol-stab} with $l = 0, 1$, we obtain
\begin{equation*}
h_T^{-1} \| u - \Pi u \|_T + \| \nabla ( u - \Pi u ) \|_T
\leq h_T^{-1} \| u - \bar u \|_T + \| \nabla u \|_T + C h_T^{-1-d/2} \| u - \bar u \|_{L^1(O_T)} ,
\end{equation*}
and \eqref{eq:Eh-interpol} follows from the two Poincar\'e bounds.
\end{proof}

The $L^2$ stability of the extension needs only Assumption~\ref{ass:local}; in order to prove its $H^1$ stability
(Lemma~\ref{lem:extstab} below) we estimate the difference between nodal values of a constrained element via chains of free elements connecting their reading elements. The existence of such chains is first assumed; we return to sufficient conditions
for its validity in Section~\ref{sec:chain} and to its numerical verification in Section~\ref{sec:numerics}. We state our results in terms of this condition rather than the stability it gives, since it is a combinatorial condition on the mesh and the reading map that can be checked directly.

\begin{assumption}[{\bf Chain condition}]\label{ass:chain}
For the reading map of the space there is $N_0 \in \mathbb{N}$ such that for every
$T \in \mcT_h$ and every pair of nodes $x_i, x_j$ of $T$, possibly equal, every $M \in \mcP_i$ and every
$M' \in \mcP_j$ are joined by a chain of free elements $M_0 = M, \dots, M_J = M'$,
consecutive elements sharing a vertex, with $J + 1 \leq N_0$; here
$\mcP_i = \mcT_{h,i} \cap \mcF_h$ if $x_i$ is free.
\end{assumption}

\begin{lem}[{\bf Extension stability}]\label{lem:extstab}
Assume~\ref{ass:local}, and for $j = 1$ also~\ref{ass:chain}. Then
\begin{align}\label{eq:Eh-stab}
\| \nabla^j v \|_{\Omega_h} \leq C \| \nabla^j v \|_{\Omega_h^{\mcF}}, \qquad j = 0, 1, \quad v \in V_{h,m}^E .
\end{align}
\eqref{eq:Eh-stab} also holds with $\nabla^j v$ replaced by
$h^\alpha \nabla^j v$, for any fixed $\alpha$.
\end{lem}

\begin{proof}
It suffices to show that, for $T \in \mcT_h$ and $v \in V_{h,m}^E$,
\begin{equation}\label{eq:extstab-loc}
\| \nabla^j v \|_T \leq C \| \nabla^j v \|_{D_T} ,
\end{equation}
where $D_T$ is the union of the free elements $M$ with
$\operatorname{dist}(M, T) \leq R h_T$ and $R^{-1} h_T \leq h_M \leq R h_T$, $R \geq 1$
depending only on $C_A$, $\sigma$ and $N_0$, chosen below so that $D_T$ contains the reading
elements of the nodes of $T$ and the chains joining them. Indeed, by \eqref{eq:S3} each
free element lies in $D_T$ for boundedly many $T$, so summing \eqref{eq:extstab-loc} over
$T$ gives the lemma; and since $h$ is comparable to $h_T$ on $T \cup D_T$, the same holds with
$h^\alpha \nabla^j v$.

Let $T \in \mcT_h$, $v \in V_{h,m}^E$ and $p \in P_m$. At
a constrained node $v(x_i) = \ell_i(v)$ by \eqref{eq:Eh-def} and $p(x_i) = \ell_i(p)$ by
Definition~\ref{def:Eh}. Hence, by Assumption~\ref{ass:local}, and trivially at
a free node, \eqref{eq:S1} applied to $(v - p)|_T$
gives, with the first maximum over the nodes $x_i$ of $T$,
\begin{equation}\label{eq:extstab-nodal}
\| \nabla^j v \|_T \leq \| \nabla^j p \|_T
+ C h_T^{d/2 - j} \max_{x_i} \, \max_{M \in \mcP_i} \| v - p \|_{L^\infty(M)} .
\end{equation}

For $j = 0$ we take $p = 0$. By \eqref{eq:S2} with $R = 0$,
$\| v \|_{L^\infty(M)} \leq C h_M^{-d/2} \| v \|_M$, and by \eqref{eq:anchorinterior}, which
holds at a free node with $C_A$ replaced by $C(\sigma)$, $h_M \geq C^{-1} h_T$ and, for $R$ large
enough, $M \subset D_T$; whence \eqref{eq:extstab-loc}.

For $j = 1$, let $x_k$ be a node of $T$, $M_* \in \mcP_k$ and $p = (v|_{M_*})^e$, so that
$v = p$ on $M_*$. For a node $x_i$
of $T$ and $M \in \mcP_i$, let $M_0 = M_*, \dots, M_J = M$ be the chain of
Assumption~\ref{ass:chain}, $p_l = (v|_{M_l})^e$, and $y_l$ a common vertex of $M_{l-1}$ and $M_l$, where
$p_{l-1}(y_l) = p_l(y_l)$ by continuity of $v$. Then, for $x \in M$,
\begin{equation}\label{eq:extstab-telescope}
(v - p)(x) = \sum_{l=1}^{J} \Big( \big( p_l(x) - p_l(y_l) \big) - \big( p_{l-1}(x) - p_{l-1}(y_l) \big) \Big) .
\end{equation}
Consecutive elements of the chain have diameters within a factor $C(\sigma)$, hence all
within $C(\sigma)^{N_0}$, so by \eqref{eq:anchorinterior} there is
$r = r(C_A, \sigma, N_0)$ such that the convex set
$B_l = \{ x \in \IR^d : \operatorname{dist}(x, M_l) \leq r h_{M_l} \}$ contains $T$ and the
chain, and $M_l \subset D_T$ for $R$ large enough. By the mean value theorem on $B_l$
and \eqref{eq:S2} with $R = r$, applied to $\nabla p_l = (\nabla v|_{M_l})^e$,
\begin{equation*}
| p_l(x) - p_l(y) | \leq C h_{M_l}^{1 - d/2} \| \nabla v \|_{M_l}
\leq C h_T^{1 - d/2} \| \nabla v \|_{D_T}, \qquad x, y \in B_l .
\end{equation*}
By \eqref{eq:extstab-telescope}, the maximum in \eqref{eq:extstab-nodal} is bounded by
$C h_T^{1 - d/2} \| \nabla v \|_{D_T}$, and
$\| \nabla p \|_T \leq |T|^{1/2} \sup_{B_0} | \nabla p | \leq C \| \nabla v \|_{M_*}$ by
\eqref{eq:S2}; with \eqref{eq:extstab-nodal} this gives \eqref{eq:extstab-loc} for $j = 1$.
\end{proof}

\section{The constrained Taylor--Hood pair}\label{sec:spaces}

For the $P_{k+1}$--$P_k$ Taylor--Hood pair, $k \geq 1$, we define the velocity and pressure
spaces separately; each is a constrained space of Section~\ref{sec:constrained}, with its own
set of constrained elements and reading map; the
velocity may be enriched by element bubbles on velocity-free elements. In the definition below, the elements with bubbles form
a set $\mcB$ of velocity-free elements, which is chosen when concrete methods are specified in
Section~\ref{sec:twospaces}.

\begin{defn}[{\bf The spaces}]\label{def:extendedpair}
The \emph{pressure space} is $Q_h^E = V_{h,k}^E \cap L^2_0(\Omega)$. The
\emph{velocity space} is
\begin{equation}\label{eq:W}
W_h = [V_{h,k+1}^E]^d \oplus B_h, \qquad B_h = \bigoplus_{K \in \mcB} B_K ,
\end{equation}
where
$B_K = \{ \hat b \circ F_K^{-1} : \hat b \in \hat B \}$, extended by zero outside $K$. Here
$F_K$ is the affine map of the reference simplex $\hat T$ onto $K$, and $\hat B$ a fixed finite-dimensional space
of vector polynomials on $\hat T$ that vanish on $\partial \hat T$ and at the interior nodes of
$P_{k+1}(\hat T)$.
\end{defn}

\noindent The sum
\eqref{eq:W} is direct, since a function of $[V_{h,k+1}]^d$ that vanishes at the nodes is zero;
$\mcB = \emptyset$ gives $W_h = [V_{h,k+1}^E]^d$. The passage from norms over $\Omega_h$ to norms
over $\Omega$ rests on the following bound.

\begin{lem}[{\bf Norm equivalence on a large part of an element}]\label{lem:remez}
Let $T \in \widetilde{\mcT}_h$, $m\geq 1$ a fixed degree, $\theta \in (0,1]$ and
$S \subset T$ measurable with $|S| \geq \theta |T|$. Then, for $p \in P_m(T)$,
\begin{equation}
\| p \|_T \leq C \, \| p \|_S , \qquad
\| p \|_{L^\infty(T)} \leq C \, |T|^{-1} \| p \|_{L^1(S)} ,
\end{equation}
with $C$ depending only on $\theta$, $m$, $d$ and $\sigma$.
\end{lem}

\begin{proof}
Let $M = \max_T |p|$, $\tau = (\theta/8d\sigma^d)^m$ and
$E = \{ x \in T : |p(x)| < \tau M \}$, and let $B$ be a ball of radius $h_T$ containing $T$,
so that $|B| \leq \sigma^d |T|$ by shape regularity. The Remez
inequality \cite[(8)]{BG73}, 
$\max_B |p| \leq \tfrac12 (4d\,|B|/|E|)^m \sup_E |p|$ for measurable $E \subset B$, gives
$|E| \leq 4d\,\tau^{1/m} |B| \leq \theta |T|/2$, so $|S \setminus E| \geq \theta |T|/2$, where $|p| \geq \tau M$, whence
\begin{equation*}
\| p \|_{L^1(S)} \geq \tau M \, \theta |T| / 2
\qquad\text{and}\qquad
\| p \|_T^2 \leq |T| M^2 \leq \frac{2}{\theta \tau^2} \, \| p \|_S^2 ,
\end{equation*}
which are the two inequalities of the lemma.
\end{proof}

Proposition~\ref{prop:stability} below shows that norms over $\Omega$ and
over $\Omega_h$ are equivalent on both spaces, uniformly in the position of
$\partial\Omega$.
For the gradients, part (a) rests on Assumption~\ref{ass:chain} via Lemma~\ref{lem:extstab}.

Part (b), which is all the coercivity of $a_h$ needs, follows without Assumption~\ref{ass:chain}, from a condition that holds on fine meshes.
To state it we use that $\Omega$ is a Lipschitz domain: every $x_0 \in \partial\Omega$ has a
\emph{local chart}, that is, Cartesian coordinates $y = (y', y_d)$ with origin at $x_0$, a
radius $r_0 > 0$ and a function $\zeta$ with $\zeta(0) = 0$, Lipschitz with constant $L_0$,
such that
\begin{equation*}
\Omega \cap B(x_0, r_0) = \{ y \in B(x_0, r_0) : y_d > \zeta(y') \} .
\end{equation*}
Here $r_0$ and $L_0$ may vary with $x_0$, and $L_0$ is bounded in terms of $\Omega$.
In the proof of Proposition~\ref{prop:stability} we shall use that the following assumption implies that the elements from which the nodes of a cut element
read lie in one chart with it, so that they are connected through $\Omega$. It holds on
meshes fine enough near $\partial\Omega$, whereas Assumption~\ref{ass:chain} may fail however
fine the mesh is (Section~\ref{sec:chain}).

\begin{assumptionprime}[{\bf Resolved boundary}]\label{ass:chainprime}
For the reading map of the space,
$h(x_0) \leq c_* r_0/(1+L_0)^2$ for every $x_0 \in \partial\Omega$, where $c_* > 0$ depends
only on $\sigma$ and $C_A$ (see the proof of Proposition~\ref{prop:stability} below).
\end{assumptionprime}

\begin{prop}[{\bf Norm equivalence}]\label{prop:stability}\leavevmode
\begin{parts}
\item Under Assumption~\ref{ass:local} and, for $j = 1$, Assumption~\ref{ass:chain}
for the respective space, with $\Omega_h^{\mcF}$ its free region,
\begin{equation}\label{eq:Wextstab}
\| \nabla^j v \|_{\Omega_h} \leq C \| \nabla^j v \|_{\Omega_h^{\mcF}} \leq C \| \nabla^j v \|_{\Omega}, \qquad j = 0, 1, \quad v \in W_h \text{ and } v \in V_{h,k}^E ;
\end{equation}
in particular $\| \cdot \|_\Omega$ is a norm on both spaces.
\item Under Assumptions~\ref{ass:local} and~\ref{ass:chainprime} for the respective space,
\begin{equation}\label{eq:Oextstab}
\| \nabla v \|_{\Omega_h} \leq C \, \| \nabla v \|_{\Omega}, \qquad v \in W_h \text{ and } v \in V_{h,k}^E ,
\end{equation}
with $C$ depending only on
$\theta$, $\Omega$, $C_A$ and $C_U$.
\end{parts}
\end{prop}

\begin{proof}
For $v \in V_{h,k}^E$ the first inequality in \eqref{eq:Wextstab} is
Lemma~\ref{lem:extstab}. For $v \in W_h$ let $w \in [V_{h,k+1}^E]^d$ be its component in
\eqref{eq:W}. The functions of $B_h$ vanish at the nodes of $V_{h,k+1}$, so on each element $w$ is
the Lagrange interpolant of $v$, and $\| \nabla^j w \|_T \leq C \| \nabla^j v \|_T$ by
scaling, the interpolant reproducing constants. Since $v = w$ outside the elements of $\mcB$,
which are free, Lemma~\ref{lem:extstab} for $w$ gives
\begin{equation*}
\| \nabla^j v \|_{\Omega_h \setminus \Omega_h^{\mcF}} \leq C \| \nabla^j w \|_{\Omega_h^{\mcF}}
\leq C \| \nabla^j v \|_{\Omega_h^{\mcF}} .
\end{equation*}
The second inequality follows from Lemma~\ref{lem:remez} with $S = K \cap \Omega$ on each free
element $K$, which is $\theta$-fat by Definition~\ref{def:free}, and the case $j = 0$ gives
the last assertion.

It suffices to show \eqref{eq:Oextstab} for $v \in V_{h,m}^E$; the passage to $W_h$ is
as above, with Lemma~\ref{lem:remez} on the elements of $\mcB$. On a $\theta$-fat element $T$, Lemma~\ref{lem:remez} with $S = T \cap \Omega$ gives
$\| \nabla v \|_T \leq C \| \nabla v \|_{T \cap \Omega}$. We shall show that a
$\theta$-lean element $T$ satisfies
\begin{equation}\label{eq:lean}
\| \nabla v \|_T \leq C h_T^{-d/2} \| \nabla v \|_{L^1(\Omega \cap B(x, R h_T))}, \qquad x \in T ,
\end{equation}
with $R$ depending only on $\Omega$ and $C_A$.

Let $T$ be $\theta$-lean. Then $T$ is cut, and we fix $x_0 \in T \cap \partial\Omega$. We
first bound $\nabla v$ on $T$ by the nodal values. For $a \in \IR$, \eqref{eq:S1} gives
$\| \nabla v \|_T \leq C h_T^{d/2-1} \max_{x_i \in T} |v(x_i) - a|$. A node $x_i$ of $T$ is
read from the free elements $M \in \mcP_i$, and the reading reproduces constants by
Definition~\ref{def:Eh}, so Assumption~\ref{ass:local} gives
$|v(x_i) - a| \leq C_U \max_{M \in \mcP_i} \| v - a \|_{L^\infty(M)}$. Since $M$ is
$\theta$-fat and $(v - a)|_M \in P_m(M)$, Lemma~\ref{lem:remez} with $S = M \cap \Omega$ bounds
$\| v - a \|_{L^\infty(M)}$ by $C \, |M|^{-1} \| v - a \|_{L^1(M \cap \Omega)}$, and
$|M| \geq c \, h_T^d$ by \eqref{eq:anchorinterior} and shape regularity. Hence, for every $a \in \IR$,
\begin{equation}\label{eq:lean-nodal}
\| \nabla v \|_T \leq C h_T^{-d/2-1} \max_{x_i \in T} \, \max_{M \in \mcP_i} \| v - a \|_{L^1(M \cap \Omega)} .
\end{equation}

Next, we connect the reading elements through $\Omega$. By \eqref{eq:anchorinterior} for a
constrained node and by shape regularity for a free one, they lie within $R_1 h_T$ of $x_0$,
with $R_1$ depending only on $C_A$ and $\sigma$. In a local chart at $x_0$, with $\partial\Omega$ the graph of $\zeta$, let
$\ell = 2(1+L_0) R_1 h_T$ and
\begin{equation*}
U = \{ y : |y'| < \ell, \ \zeta(y') < y_d < \zeta(y') + \ell \} .
\end{equation*}
Since $|\zeta(y')| \leq L_0 |y'|$, $U$ lies in $B(x_0, (2+L_0)\ell)$, and
$(2+L_0)\ell \leq 4(1+L_0)^2 R_1 h_T \leq r_0$ for $c_* = 1/(4R_1)$, since
$h_T \leq h(x_0)$; thus
$U \subset \Omega$. For the same reason a point of $M \cap \Omega$ lies at height at most
$(1+L_0) R_1 h_T = \ell/2$ above the graph, so $M \cap \Omega \subset U$ for every reading
element $M$ of a node of $T$.

It remains to bound the right side of \eqref{eq:lean-nodal} by a Poincar\'e inequality on
$U$. The map $(y', s) \mapsto (y', \zeta(y') + s)$ takes the cylinder
$\{ |y'| < \ell, \ 0 < s < \ell \}$ onto $U$, is bi-Lipschitz with constants depending only
on $L_0$, and has Jacobian $1$, so the Poincar\'e inequality on the cylinder gives
$\| v - a \|_{L^1(U)} \leq C \ell \, \| \nabla v \|_{L^1(U)}$ with $a$ the mean of $v$ over
$U$. With this $a$ in \eqref{eq:lean-nodal}, since $M \cap \Omega \subset U \subset B(x, R h_T)$
for $x \in T$ with $R = 2(1+L_0)(2+L_0) R_1 + 1$, we obtain \eqref{eq:lean}.

Finally, we sum: Lemma~\ref{lem:remez} over the $\theta$-fat elements and \eqref{eq:lean}
over the $\theta$-lean elements, the latter by the Hardy--Littlewood maximal theorem as in
\eqref{eq:maximal}, applied to $\nabla v$ extended by zero outside $\Omega$, whence \eqref{eq:Oextstab} follows.
\end{proof}

The continuity and coercivity of $a_h$ (Proposition~\ref{prop:discrete} below) rest on the
following trace inequalities on cut elements.

\begin{lem}[{\bf Trace inequalities on cut elements}]\label{lem:trace}
For $T \in \mcT_h$,
\begin{align}
\label{eq:polytrace}
h_T \| w \|^2_{\partial \Omega \cap T} &\leq C \| w \|^2_{T}, \qquad w \in P_{m}(T), \ m \text{ a fixed degree},
\\
\label{eq:H1trace}
\| v \|^2_{\partial \Omega \cap T} &\leq C \bigl( h_T^{-1} \| v \|^2_{T} + h_T \| \nabla v \|^2_{T} \bigr), \qquad v \in H^1(T).
\end{align}
Under Assumptions~\ref{ass:local} and~\ref{ass:chainprime} for the velocity space,
\begin{equation}\label{eq:CNbound}
\| h^{1/2} \nabla_n v \|^2_{\partial \Omega} \leq C_I \| \nabla v \|^2_\Omega , \qquad v \in W_h ,
\end{equation}
with $C_I = C_I(\theta)$ independent of $h$ and of the position of $\partial\Omega$.
\end{lem}

\begin{proof}
For a cut element, \eqref{eq:H1trace} is \cite[Lemma~1]{GO18}, proved there for a
Lipschitz domain and a shape-regular mesh; for an uncut element,
$\partial\Omega \cap T \subset \partial T$ and \eqref{eq:H1trace} is the standard scaled
trace inequality. The bound \eqref{eq:polytrace} follows from \eqref{eq:H1trace} and the
inverse estimate in \eqref{eq:S1}. Summing \eqref{eq:polytrace} with $w = \nabla v$ over the
elements and using \eqref{eq:Oextstab} gives \eqref{eq:CNbound} with a constant independent of $h$ and of the
position of $\partial\Omega$.
\end{proof}

For $q \in H^1(\Omega_h)$ and
$D \subset \Omega_h$ let $| q |_{h,D} = \| h \nabla q \|_D$, and let
$\tn v \tn^2_h = \| \nabla v \|^2_\Omega + \| h^{1/2} \nabla_n v \|^2_{\partial \Omega} + \| h^{-1/2} v \|^2_{\partial \Omega}$.

\begin{prop}[{\bf The discrete problem}]\label{prop:discrete}
Assume~\ref{ass:local} for both spaces and~\ref{ass:chainprime} for the velocity space.
\begin{parts}
\item \emph{Continuity.} $| a_h(v,w) | \leq C \tn v \tn_h \tn w \tn_h$ for
$v, w \in W_h + [H^2(\Omega)]^d$; $| b(v,q) | \leq C \tn v \tn_h \| q \|_\Omega$ for
$v \in W_h + [H^2(\Omega)]^d$, $q \in Q_h^E$; and
$| b(v,q) | \leq C \tn v \tn_h ( \| q \|_{\Omega_h} + | q |_{h,\Omega_h} )$ for $v \in W_h$,
$q \in Q_h^E + H^1(\Omega)$.
\item \emph{Coercivity.} If $\gamma \geq 2 C_I$, then $\tn v \tn_h^2 \leq C a_h(v,v)$ for
$v \in W_h$.
\item \emph{Consistency.} If $(u,p)$ solves the Stokes problem with
$u \in [H^2(\Omega)]^d$ and $p \in H^1(\Omega)$, then $(u,p)$ satisfies \eqref{eq:fem}, and
$a_h(u - u_h, v) + b(v, p - p_h) = 0$ and $b(u - u_h, q) = 0$ for $v \in W_h$, $q \in Q_h^E$.
\end{parts}
\end{prop}

\begin{proof}
(a) The bound on $a_h$ follows from \eqref{eq:ah} by the Cauchy--Schwarz inequality. Since
$b(v,q) = - (\nabla \cdot v, q)_\Omega + (v \cdot n, q)_{\partial\Omega}$,
\begin{equation*}
| b(v,q) | \leq C \tn v \tn_h \big( \| q \|_\Omega + \| h^{1/2} q \|_{\partial\Omega} \big) ,
\end{equation*}
and summing \eqref{eq:polytrace}, respectively \eqref{eq:H1trace}, over the elements bounds
$\| h^{1/2} q \|_{\partial\Omega}$ by $C \| q \|_{\Omega_h}$ for $q \in Q_h^E$, which
Proposition~\ref{prop:stability} bounds by $C \| q \|_\Omega$, and by
$C ( \| q \|_{\Omega_h} + | q |_{h,\Omega_h} )$ for $q \in Q_h^E + H^1(\Omega)$.

(b) By \eqref{eq:CNbound}, $\gamma \geq 2 C_I$ and Young's inequality with weight $2/(3C_I)$,
$a_h(v,v) \geq \frac13 \| \nabla v \|^2_\Omega + \frac{\gamma}{4} \| h^{-1/2} v \|^2_{\partial\Omega}$,
and \eqref{eq:CNbound} bounds the middle term of $\tn v \tn_h^2$ by
$C_I \| \nabla v \|^2_\Omega$.

(c) Green's formula and \eqref{eq:stokes} give \eqref{eq:fem} for $(u,p)$, as in
\cite[Lemma~1]{HH02}, and subtracting \eqref{eq:fem} for $(u_h,p_h)$ gives the two relations.
\end{proof}

\section{Inf-sup stability and convergence}\label{sec:infsup}

We now construct a Fortin operator under a local kernel condition (Theorem~\ref{thm:fortinM}
below) and deduce inf-sup stability, convergence and a bound on the condition number.

Let $\Fp$ be the free elements of the pressure space. For $M \in \Fp$ and
$R \in \mathbb{N}$ let $\omega_R(M)$ be the union of the elements
$T \in \mcT_h$ for which there is a chain $M = T_0, T_1, \dots, T_J = T$ of elements of
$\mcT_h$ with $J \leq R$, consecutive elements sharing a vertex (as in
Assumption~\ref{ass:chain}). Let
\begin{equation}
V_M = \{ v \in W_h : \operatorname{supp} v \subset \omega_R(M) \} .
\end{equation}

\begin{assumption}[{\bf Local kernel condition}]\label{ass:localkernel}
There are $R \in \mathbb{N}$ and $\beta_0 > 0$, independent of the mesh and of the position of
$\partial\Omega$ relative to the mesh, such that for every $M \in \Fp$ and every
$q \in Q_h^E$
\begin{equation}\label{eq:localkernel}
\sup_{v \in V_M \setminus \{0\}} \frac{b(v,q)}{\| v \|_{\Omega_h}} \geq \beta_0 \, \| \nabla q \|_M .
\end{equation}
\end{assumption}

Assumption~\ref{ass:localkernel} is a local inf-sup condition on the pressure-free
elements, of the kind that follows from Stenberg's macroelement condition \cite{Ste84,Ste90}: if
$b(v,q) = 0$ for all $v \in V_M$, then $q$ is constant on $M$, so the local kernel consists of
the constants, hence the name. In Stenberg's setting the local constant is uniform by scaling
and compactness, the macroelements being of finitely many types. Here $V_M$ depends on the
position of $\partial\Omega$ and on the reading maps, so we
assume that $\beta_0$ is independent of the cuts.

Stenberg derives the global inf-sup condition from the local ones with the test function
$\sum_M v_M$ \cite{Ste90}; a Fortin operator then exists by the converse of
Fortin's lemma \cite{EG21}, but only as an abstract right inverse of the discrete
divergence. Below the Fortin operator is given by a formula, local except for a symmetric
positive definite pressure problem, where the divergence correction $D_h q$ is Stenberg's test
function with $v_M$ chosen linearly in $q$. The passage from the local condition to $\| q \|_\Omega$ goes
through the seminorm $| q |_{h,\Omega_h}$, in \eqref{eq:fortinM-coer} below and
Corollary~\ref{thm:mainpatch}, as in Verf\"urth \cite{Ver84}.

\begin{defn}[{\bf Divergence correction $D_h$ and the form $\ta$}]\label{def:divcorr}
For $M \in \Fp$ and $q \in Q_h^E$ let $v_M(q)$ be the $L^2(\Omega_h)$-projection onto $V_M$
of $\nabla q$ extended by zero outside $\Omega$, that is, $( v_M(q), w )_{\Omega_h} = b(w, q)$
for all $w \in V_M$, and let
\begin{align}
D_h q &= \sum_{M \in \Fp} h_M^2 \, v_M(q) \in W_h, \qquad q \in Q_h^E, \\
\label{eq:taDef}
\ta(q,z) &= b( D_h q, z ) = \sum_{M \in \Fp} h_M^2 \, ( v_M(q), v_M(z) )_{\Omega_h},
\qquad q, z \in Q_h^E .
\end{align}
\end{defn}

\begin{thm}[{\bf Fortin operator}]\label{thm:fortinM}
Assume~\ref{ass:local} for both spaces, \ref{ass:chain} for the pressure space and~\ref{ass:localkernel}. Then $\ta$ is an inner product on
$Q_h^E$, and with $Z_h v \in Q_h^E$ defined by $\ta( Z_h v, q ) = b( v, q )$ for
$q \in Q_h^E$, $v \in [L^2(\Omega)]^d$,
\begin{equation}\label{eq:fortinM-def}
\pi_h^F = \pi_h^E + D_h Z_h ( I - \pi_h^E )
\end{equation}
is a Fortin operator for $W_h \times Q_h^E$: $b( v - \pi_h^F v, q ) = 0$ for
$q \in Q_h^E$, $v \in [L^2(\Omega)]^d$, and $\tn \pi_h^F v \tn_h \leq C \| v \|_{H^1(\Omega)}$ for
$v \in [H^1_0(\Omega)]^d$. Moreover, for $v \in [H^1(\Omega)]^d$,
\begin{equation}\label{eq:fortinM-H1}
\| \nabla ( v - \pi_h^F v ) \|_{\Omega_h} + \| h^{-1/2} ( v - \pi_h^F v ) \|_{\partial\Omega}
\leq C \| v \|_{H^1(\Omega)} .
\end{equation}
\end{thm}

\begin{proof}
By \eqref{eq:taDef}, $\ta$ is symmetric and positive semidefinite. Let $M \in \Fp$ and
$q \in Q_h^E$. By the definition of $v_M(q)$, the supremum in \eqref{eq:localkernel} is at
most $\| v_M(q) \|_{\Omega_h}$, so that $\beta_0 \| \nabla q \|_M \leq \| v_M(q) \|_{\Omega_h}$. Since $h = h_M$ in the interior of $M$
and the free region of the pressure space is $\bigcup_{M \in \Fp} M$, Lemma~\ref{lem:extstab}
for the pressure space, with $j = 1$ and the weight $h$, therefore gives
\begin{equation}\label{eq:fortinM-coer}
| q |^2_{h,\Omega_h} \leq C \sum_{M \in \Fp} h_M^2 \| \nabla q \|^2_M
\leq C \beta_0^{-2} \, \ta(q,q), \qquad q \in Q_h^E ,
\end{equation}
where $C$ does not depend on $\beta_0$. If $\ta(q,q) = 0$, then $\nabla q = 0$, so $q$, having
mean value zero on the connected domain $\Omega$, vanishes there, and $q = 0$ by
Proposition~\ref{prop:stability}. Thus $\ta$ is an inner product on $Q_h^E$, and $Z_h$ is
well defined and linear.

To bound $D_h Z_h$, let $z \in Q_h^E$ and $T \in \mcT_h$. An element $M \in \Fp$ with $T \subset \omega_R(M)$
is joined to $T$ by a chain of at most $R + 1$ elements, so that by shape regularity $C^{-1} h_T \leq h_M \leq C h_T$ and
$\operatorname{dist}(M, T) \leq C h_T$, and by \eqref{eq:S3} there are boundedly many such
$M$. For the other $M \in \Fp$, $v_M(z)$ vanishes on $T$, since its support lies in
$\omega_R(M)$. As $h \geq h_T$ on $T$, we obtain
\begin{equation*}
\| h^{-1} D_h z \|^2_T \leq C \sum_{M \in \Fp, \, T \subset \omega_R(M)} h_M^2 \| v_M(z) \|^2_T ,
\end{equation*}
and summation over $T \in \mcT_h$ gives, by \eqref{eq:taDef},
\begin{equation}\label{eq:fortinM-Dh}
\| h^{-1} D_h z \|^2_{\Omega_h} \leq C \sum_{M \in \Fp} h_M^2 \| v_M(z) \|^2_{\Omega_h}
= C \, \ta(z,z) .
\end{equation}
For $v \in [L^2(\Omega)]^d$ and $z = Z_h v$, the definition of $Z_h$ and
\eqref{eq:fortinM-coer} give
$\ta(z,z) = (v, \nabla z)_\Omega \leq \| h^{-1} v \|_\Omega \, | z |_{h,\Omega_h}
\leq C \beta_0^{-1} \| h^{-1} v \|_\Omega \, \ta(z,z)^{1/2}$, and with \eqref{eq:fortinM-Dh}
we find that
\begin{equation}\label{eq:fortinM-Zh}
\| h^{-1} D_h Z_h v \|_{\Omega_h} \leq C \beta_0^{-1} \| h^{-1} v \|_\Omega ,
\qquad v \in [L^2(\Omega)]^d .
\end{equation}

Next, for $v \in [L^2(\Omega)]^d$, $w = v - \pi_h^E v$ and $q \in Q_h^E$, \eqref{eq:taDef} and the definition of $Z_h$ give
$b( v - \pi_h^F v, q ) = b(w,q) - b( D_h Z_h w, q ) = b(w,q) - \ta( Z_h w, q ) = 0$.

It remains to prove the stability. Let $v \in [H^1(\Omega)]^d$, $w = v - \pi_h^E v$ on
$\Omega_h$ and $z = Z_h w$, so that $\pi_h^F v = \pi_h^E v + D_h z$ and
$v - \pi_h^F v = w - D_h z$ on $\Omega_h$; we bound $\nabla \pi_h^E v$, $w$ and $D_h z$ in
turn. The functions of $W_h$
are polynomials of bounded degree on each element, and
$h_T \leq h \leq C h_T$ on $T \in \mcT_h$; hence \eqref{eq:polytrace} on each $T$, and for
the second bound also the inverse estimate in \eqref{eq:S1}, give
\begin{equation}\label{eq:fortinM-tn}
\tn \pi_h^E v \tn^2_h \leq C \big( \| \nabla \pi_h^E v \|^2_{\Omega_h}
+ \| h^{-1/2} \pi_h^E v \|^2_{\partial\Omega} \big), \qquad
\tn D_h z \tn_h + \| \nabla D_h z \|_{\Omega_h} \leq C \| h^{-1} D_h z \|_{\Omega_h} .
\end{equation}
By \eqref{eq:Eh-interpol}, \eqref{eq:maximal}, and the boundedness of $E^{\mathrm{S}}$ from $H^1(\Omega)$ to
$H^1(\IR^d)$,
\begin{equation}\label{eq:fortinM-e}
\sum_{T \in \mcT_h} \big( h_T^{-2} \| w \|^2_T + \| \nabla w \|^2_T \big)
\leq C \sum_{T \in \mcT_h} \big( \| \nabla v \|^2_T + h_T^{-d} \| \nabla v \|^2_{L^1(O_T)} \big)
\leq C \| v \|^2_{H^1(\Omega)} .
\end{equation}
Thus $\| \nabla \pi_h^E v \|_{\Omega_h} \leq \| \nabla v \|_{\Omega_h} + \| \nabla w \|_{\Omega_h}
\leq C \| v \|_{H^1(\Omega)}$. By \eqref{eq:H1trace} on each $T$ and \eqref{eq:fortinM-e},
\begin{equation*}
\| h^{-1/2} w \|^2_{\partial\Omega}
\leq \sum_{T \in \mcT_h} h_T^{-1} \| w \|^2_{\partial\Omega \cap T}
\leq C \sum_{T \in \mcT_h} \big( h_T^{-2} \| w \|^2_T + \| \nabla w \|^2_T \big)
\leq C \| v \|^2_{H^1(\Omega)} .
\end{equation*}
Finally, by the second bound in \eqref{eq:fortinM-tn}, \eqref{eq:fortinM-Zh} and
\eqref{eq:fortinM-e},
\begin{equation*}
\tn D_h z \tn_h \leq C \| h^{-1} D_h z \|_{\Omega_h} \leq C \beta_0^{-1} \| h^{-1} w \|_\Omega
\leq C \beta_0^{-1} \| v \|_{H^1(\Omega)} .
\end{equation*}
The last two estimates and \eqref{eq:fortinM-e} give \eqref{eq:fortinM-H1}. If
$v \in [H^1_0(\Omega)]^d$, then $\pi_h^E v = - w$ on $\partial\Omega$, and the first bound in
\eqref{eq:fortinM-tn} with the estimates for $\nabla \pi_h^E v$ and $h^{-1/2} w$ gives
$\tn \pi_h^E v \tn_h \leq C \| v \|_{H^1(\Omega)}$, and hence
$\tn \pi_h^F v \tn_h \leq C ( 1 + \beta_0^{-1} ) \| v \|_{H^1(\Omega)}$, where $C$ does not
depend on $\beta_0$.
\end{proof}

\noindent We remark that Assumption~\ref{ass:chain} enters the proof of
Theorem~\ref{thm:fortinM} only through the stability \eqref{eq:Eh-stab} of the extension of the pressure, in the first inequality of \eqref{eq:fortinM-coer}.
Proposition~\ref{prop:stability}(b) does not suffice there: it bounds $\nabla q$ on
$\Omega_h$ by $\nabla q$ on all of $\Omega$, whereas Assumption~\ref{ass:localkernel}
controls $\nabla q$ only on the pressure-free elements.

\begin{cor}[{\bf Inf-sup stability}]\label{thm:mainpatch}
Under the assumptions of Theorem~\ref{thm:fortinM},
\begin{equation}\label{eq:infsup-patch}
\| q \|_\Omega \leq C \sup_{v \in W_h} \frac{b(v,q)}{\tn v \tn_h}, \qquad q \in Q_h^E .
\end{equation}
\end{cor}

\begin{proof}
Let $q \in Q_h^E$. Since $q \in L^2_0(\Omega)$, there is $v \in [H^1_0(\Omega)]^d$ with
$\nabla \cdot v = - q$ and $\| v \|_{H^1(\Omega)} \leq C \| q \|_\Omega$
\cite[Chapter~I, Corollary~2.4]{GR86}. Then $b(v,q) = \| q \|^2_\Omega$, and by
Theorem~\ref{thm:fortinM}, $b(\pi_h^F v, q) = \| q \|^2_\Omega$ and
$\tn \pi_h^F v \tn_h \leq C \| q \|_\Omega$, whence \eqref{eq:infsup-patch} follows.
\end{proof}

Optimal order convergence now follows from inf-sup stability and the approximation property of Lemma~\ref{lem:Ehinterpol}.

\begin{thm}[{\bf Convergence}]\label{thm:main-convergence}
Assume~\ref{ass:local} for both spaces, \ref{ass:chain} for the pressure space,
\ref{ass:chainprime} for the velocity space and~\ref{ass:localkernel}. Let
$O_T$ be the larger of the balls of Lemma~\ref{lem:Ehinterpol} for the two spaces, and let $(u,p)$
solve the Stokes problem with $u \in [H^{k+2}(\Omega)]^d$ and
$p \in H^{k+1}(\Omega) \cap L^2_0(\Omega)$. Then \eqref{eq:fem} has a unique solution and
\begin{equation}\label{eq:main-convergence}
\tn u - u_h \tn_h + \| p - p_h \|_\Omega \leq C \Big( \sum_{T \in \mcT_h} h_T^{2(k+1)} \big( | u |^2_{H^{k+2}(O_T)} + | p |^2_{H^{k+1}(O_T)} \big) \Big)^{1/2} .
\end{equation}
\end{thm}

\begin{proof}
By the standard argument for saddle point problems \cite[Chapter~II]{GR86}, the stability of the discrete Stokes form follows from \eqref{eq:infsup-patch}, Proposition~\ref{prop:discrete}(a) and~(b). Namely, for $(v,q) \in W_h \times Q_h^E$
there is $(v',q') \in W_h \times Q_h^E$ with
\begin{equation}\label{eq:stokes-stab}
\tn v' \tn_h + \| q' \|_\Omega \leq C \eta , \qquad
a_h(v,v') + b(v',q) + b(v,q') \geq c \, \eta^2 , \qquad
\eta = \tn v \tn_h + \| q \|_\Omega ,
\end{equation}
and uniqueness follows.

With the comparison functions $\pi_h^E u$, $\pi_h^E$ the interpolant of
Lemma~\ref{lem:Ehinterpol}, and $\pi_h^E p$ minus its mean over $\Omega$, the error estimate
follows from \eqref{eq:stokes-stab}, Proposition~\ref{prop:discrete}(a) and~(c),
\eqref{eq:H1trace} and \eqref{eq:Eh-interpol-loc} with $s = k + 2$ and
$s = k + 1$.
\end{proof}

\begin{rem}[{\bf The Fortin operator and time-dependent Stokes}]\label{rem:fortin-use}
For the error analysis of the time-dependent Stokes problem on a fixed domain a suitable comparison function satisfies the discrete divergence constraint, so that
the discrete pressure drops out of the error equation, and commutes with the time derivative. The
Fortin operator has both properties and the approximation error in the energy norm
and in $L^2$ follows from the construction, without the regularity requirements of a duality argument. Namely, the proof of Theorem~\ref{thm:fortinM}, with \eqref{eq:Eh-interpol-loc} in
place of \eqref{eq:Eh-interpol}, gives
\begin{equation*}
\tn v - \pi_h^F v \tn_h + h_{\max}^{-1} \| v - \pi_h^F v \|_\Omega
\leq C \Big( \sum_{T \in \mcT_h} h_T^{2(k+1)} | v |^2_{H^{k+2}(O_T)} \Big)^{1/2} ,
\end{equation*}
the $L^2$ bound since $\| D_h z \|_{\Omega_h} \leq h_{\max} \| h^{-1} D_h z \|_{\Omega_h}$.

Moreover, the Fortin operator applied to $u_0$ gives discrete initial data satisfying the constraint in
\eqref{eq:fem}, and on quasi-uniform meshes the mass matrix of $W_h$ is well conditioned, independent of the position of
$\partial\Omega$, by \eqref{eq:cond-mass} in the proof of Theorem~\ref{thm:condition} below.
\end{rem}

With the mean value of the pressure imposed by a Lagrange multiplier $\lambda$, we choose a
basis for $X_h = W_h \times V_{h,k}^E \times \IR$ whose coefficients are the values at
the free nodes of each space, the bubble coefficients and $\lambda$, with the basis of $B_K$,
$K \in \mcB$, obtained from a fixed basis of $\hat B$ by the affine map $F_K$. The system
matrix $\mathsf{K}$ of \eqref{eq:fem} is then the matrix of the symmetric form
\begin{equation*}
k((u,p,\lambda),(v,q,\mu)) = a_h(u,v) + b(v,p) + b(u,q) + \lambda (q,1)_\Omega + \mu (p,1)_\Omega
\end{equation*}
on $X_h$. Here $(v,q,\mu) \in X_h$ is the test function and
$\mu$ its multiplier coordinate. 

\begin{thm}[{\bf Condition numbers}]\label{thm:condition}
Let the mesh be quasi-uniform, $h_{\max} \leq \kappa \min_{T \in \mcT_h} h_T$ with $\kappa$
independent of the mesh, assume~\ref{ass:local} for both spaces, \ref{ass:chain} for the
pressure space, \ref{ass:chainprime} for the velocity space and~\ref{ass:localkernel}. Then $\mathsf{K}$ is
nonsingular and has spectral condition number at most $C h_{\max}^{-2}$.
\end{thm}
\begin{proof}
For $z \in X_h$ let $\mathsf{z}$ be its coefficient vector and $|\mathsf{z}|$ the Euclidean
norm. Following the outline of the proof of \cite[Theorem~3.1]{EG06}, we bound the condition number of
$\mathsf{K}$ by the constants in the equivalence of $|\mathsf{z}|$ with a norm on $X_h$, in
the continuity of $k$ in that norm and in its inf-sup condition. Here we take
\begin{equation*}
\| (v,q,\mu) \|_X^2 = \| v \|^2_\Omega + \| q \|^2_\Omega + h_{\max}^d \mu^2 ,
\end{equation*}
and  show that for $z, z' \in X_h$
\begin{align}
\label{eq:cond-mass}
c \, h_{\max}^d |\mathsf{z}|^2 &\leq \| z \|_X^2 \leq C h_{\max}^d |\mathsf{z}|^2 , \\
\label{eq:cond-cont}
| k(z,z') | &\leq C h_{\max}^{-2} \, \| z \|_X \, \| z' \|_X , \\
\label{eq:cond-infsup}
\sup_{z'' \in X_h} \frac{k(z,z'')}{\| z'' \|_X} &\geq c \, \| z \|_X .
\end{align}
As in steps (1)--(2) in the proof of \cite[Theorem~3.1]{EG06}, the first two give
$\| \mathsf{K} \|_2 \leq C h_{\max}^{d-2}$, and the first and the third give
$| \mathsf{K} \mathsf{z} | \geq c \, h_{\max}^d |\mathsf{z}|$, so that $\mathsf{K}$ is
nonsingular with $\| \mathsf{K}^{-1} \|_2 \leq C h_{\max}^{-d}$, whence the theorem.

We prove \eqref{eq:cond-mass} on the free elements first, and then pass to $\Omega$ by
Proposition~\ref{prop:stability}. On a free velocity element $T$, by \eqref{eq:S1}, by
scaling for the bubbles, and by quasi-uniformity, the sum $S_T$ of the squared
coefficients of $v|_T$, $v \in W_h$, satisfies
$c \, h_{\max}^d S_T \leq \| v \|^2_T \leq C h_{\max}^d S_T$. 
Every coefficient enters on at least one and, by \eqref{eq:S3}, on at most $C$ free elements,
so summing gives the equivalence of $\| v \|_{\Omega_h^{\mcF}}$ with $h_{\max}^{d/2}$ times
the norm of the velocity part of $\mathsf{z}$, and \eqref{eq:Wextstab} with $j = 0$ carries
it to $\| v \|_\Omega$. The same holds for $q \in V_{h,k}^E$, and \eqref{eq:cond-mass} follows.

The bound \eqref{eq:cond-cont} is the continuity of $k$ in the $L^2$ norms, in which each
derivative costs a factor $h_{\max}^{-1}$. For $z = (u,p,\lambda)$ and $z' = (v,q,\mu)$,
the continuity in Proposition~\ref{prop:discrete}(a), the inverse estimate in
\eqref{eq:S1} and \eqref{eq:polytrace} on each element, \eqref{eq:Wextstab} with $j = 0$
and the Cauchy--Schwarz inequality for the multiplier terms give
\begin{align*}
| k(z,z') | &\leq C h_{\max}^{-2} \| u \|_\Omega \| v \|_\Omega
+ C h_{\max}^{-1} \big( \| v \|_\Omega \| p \|_\Omega + \| u \|_\Omega \| q \|_\Omega \big) \\
&\quad + C h_{\max}^{-d/2} \big( h_{\max}^{d/2} |\lambda| \, \| q \|_\Omega
+ h_{\max}^{d/2} |\mu| \, \| p \|_\Omega \big).
\end{align*}
Since $h_{\max} \leq C$, every factor is at most $C h_{\max}^{-2}$,
which gives \eqref{eq:cond-cont}.

The lower bound \eqref{eq:cond-infsup} asks for a test function that controls each part of
$z = (u,p,\lambda)$. We split $p = r + \bar p$, with $\bar p$ the mean value of $p$ over
$\Omega$ and $r \in Q_h^E$, as $E_h 1 = 1$. The Stokes part controls $u$ and $r$: by
\eqref{eq:stokes-stab} with $(v,q) = (u,r)$ there is $(v, q_0) \in W_h \times Q_h^E$ with
$\tn v \tn_h + \| q_0 \|_\Omega \leq C \eta$ and
$a_h(u,v) + b(v,r) + b(u,q_0) \geq c \, \eta^2$, where $\eta = \tn u \tn_h + \| r \|_\Omega$.
The multiplier controls $\lambda$ and $\bar p$: taking
$z'' = (v, q_0 + \lambda, \bar p)$, we obtain, since $b(\cdot,1) = 0$ and
$(q_0,1)_\Omega = 0$,
\begin{equation*}
k(z,z'') = a_h(u,v) + b(v,r) + b(u,q_0) + |\Omega| ( \lambda^2 + \bar p^2 )
\geq c \, ( \eta^2 + \lambda^2 + \bar p^2 ) .
\end{equation*}
By the Poincar\'e--Friedrichs inequality $\| w \|_\Omega \leq C \tn w \tn_h$ for
$w \in W_h$ and $h_{\max} \leq C$,
\begin{equation*}
\| z'' \|_X^2 = \| v \|_\Omega^2 + \| q_0 + \lambda \|_\Omega^2 + h_{\max}^d \bar p^2
\leq C ( \eta^2 + \lambda^2 + \bar p^2 ) ,
\end{equation*}
and in the same way $\| z \|_X^2 \leq C ( \eta^2 + \lambda^2 + \bar p^2 )$, which proves
\eqref{eq:cond-infsup}. The theorem
follows from \eqref{eq:cond-mass}--\eqref{eq:cond-infsup}.
\end{proof}

\section{Stability of the extension in the \texorpdfstring{$H^1$}{H1} seminorm}\label{sec:chain}

The analysis of Section~\ref{sec:infsup} uses the chain condition, Assumption~\ref{ass:chain}, for one purpose only: the stability of the extension of the pressure in the $H^1$ seminorm (Lemma~\ref{lem:extstab} and the remark after Theorem~\ref{thm:fortinM}). In this section we show sufficient conditions for Assumption~\ref{ass:chain}, give examples where it fails together with the stability, and show how it may be restored by constraining further elements. Conditions of the same kind are used in cut-FEM proofs to telescope information between constrained or cut elements or nodes through chains of free or uncut elements, as in Assumption~2 of \cite{GO18} and Assumption~A3 of \cite{BHL26}, where consecutive elements share a face. The proofs of Theorems~\ref{lem:chain} and~\ref{thm:nodetached} are given in Appendix~\ref{app:chain}; here we restrict ourselves to outlines.

 We start by reducing Assumption~\ref{ass:chain} to the assumption that every free element is joined to a deep element, one away from the boundary, by a chain of boundedly many free elements; this suffices since away from the boundary all elements are uncut, and nearby ones are joined through other deep elements. The following two definitions and Theorem~\ref{lem:chain} make this precise.

\begin{defn}[{\bf Band and deep elements}]\label{def:deep}
An element $T \in \mcT_h$ is in the \emph{band} if
$\operatorname{dist}(x, \partial\Omega) < 2 h_{\max}$ for all $x \in T$, and \emph{deep}
otherwise.
\end{defn}

\begin{defn}[{\bf Free elements reaching the deep elements in $N$ steps}]\label{def:detached}
The free elements \emph{reach the deep elements in $N$ steps}, $N \geq 0$, if they
include the deep elements and every free element is joined to a deep element by a chain of
at most $N + 1$ free elements, where consecutive elements of a chain share a vertex.
\end{defn}

\begin{thm}[{\bf Deep chains}]\label{lem:chain}
Let the mesh be quasi-uniform, let $N \geq 0$, and let the free elements reach the deep elements in
$N$ steps. Then for $h_{\max}$ small enough, depending on $\Omega$, $C_A$ and $N$, every reading map satisfying Assumption~\ref{ass:local} satisfies
Assumption~\ref{ass:chain}, with $N_0$ depending only on $\Omega$, $N$, $C_A$, $\kappa$ and $\sigma$.
\end{thm}

\begin{proofidea}[Appendix~\ref{app:chain}]
Let $M$ and $M'$ be elements from which two nodes of an element are read. By Assumption~\ref{ass:local}, they lie within a bounded multiple of $h_{\max}$ of the nodes, and since the free elements reach the deep elements in $N$ steps, each is joined to a deep element by at most $N + 1$ free elements; the two deep elements are therefore within a bounded multiple of $h_{\max}$ of each other. It remains to join them by a path that keeps a distance of at least $2h_{\max}$ to $\partial\Omega$: every element the path meets is then deep, hence free, and there are boundedly many since the path is short. Far from $\partial\Omega$, the straight segment between the two deep elements is such a path. Near $\partial\Omega$, the path instead goes up from each of them a distance proportional to $h_{\max}$ in the direction $e_d$ of a local chart, crosses at that height, and comes back down; it stays away from the boundary since, in a chart, the height above the graph of the boundary bounds the distance to the boundary from below.
\end{proofidea}

In Theorem~\ref{thm:nodetached}, we use this to show that Assumption~\ref{ass:chain} follows from Assumption~\ref{ass:local} on fine quasi-uniform non-obtuse meshes when $\Omega$ satisfies an interior ball condition. 
For instance, the Kuhn (Freudenthal) triangulation of a box partitioned into cubes
is non-obtuse.

\begin{defn}[{\bf Interior ball condition; non-obtuse meshes}]\label{def:ballcond}
The domain $\Omega$ satisfies the \emph{interior ball condition at $x_0 \in \partial\Omega$}
with radius $r_s > 0$ if for every $x \in \Omega$ having $x_0$ as a nearest point of
$\partial\Omega$ the ball of radius $r_s$ centred at $x_0 + r_s u$, $u = (x - x_0)/|x - x_0|$,
lies in $\Omega$, and the \emph{interior ball condition} with radius $r_s$ if it does so at every
$x_0 \in \partial\Omega$. A mesh is \emph{non-obtuse} if no two edges of an element meet at an
angle larger than $\pi/2$.
\end{defn}

\begin{thm}[{\bf The chain condition under an interior ball condition}]\label{thm:nodetached}
Let the mesh be quasi-uniform and non-obtuse, let $\Omega$ satisfy the interior ball
condition, and let the constrained elements form a set $\mcE_h^0$ of cut elements containing
the $\theta$-lean ones. Then for $h_{\max}$ small enough, depending on $\Omega$, $r_s$,
$\kappa$, $\sigma$, $\theta$ and $C_A$, the free elements reach the deep elements in
$\lceil \kappa\sigma \rceil$ steps, and every reading map satisfying Assumption~\ref{ass:local}
satisfies Assumption~\ref{ass:chain}, with $N_0$ depending only on $\Omega$, $\kappa$, $\sigma$
and $C_A$.
\end{thm}

\begin{proofidea}[Appendix~\ref{app:chain}]
The interior ball condition gives, at the boundary point nearest to a free element near $\partial\Omega$, a ball in $\Omega$ that touches $\partial\Omega$ there; for $h_{\max}$ small compared with its radius, the ball is almost a half-space on the scale of $h_{\max}$. One walks into this ball, away from the boundary point, from a vertex of one element to a vertex of the next. Since the mesh is non-obtuse, no vertex of the next element lies behind the current one, and some vertex lies a fixed fraction of $h_{\max}$ further on, so that a deep element is reached after a bounded number of steps. The elements on the way lie in the ball, hence in $\Omega$, so they are uncut and free, and Theorem~\ref{lem:chain} applies.
\end{proofidea}

In a more general case, some free elements near the boundary may be surrounded by constrained elements in such a way that short chains are blocked.
On meshes with obtuse elements this may happen even when $\Omega$ satisfies the interior ball condition, and then not only Assumption~\ref{ass:chain} but also the stability \eqref{eq:Eh-stab} of the extension in the $H^1$ seminorm may fail, as the following example shows.

\begin{defn}[{\bf Enclosed elements}]\label{def:enclosed}
Let $\mcE_h^0$ be a set of cut elements. An element $T$ outside $\mcE_h^0$ is \emph{enclosed} if no chain of elements outside $\mcE_h^0$, consecutive elements sharing a vertex, joins $T$ to a deep element.
\end{defn}

\begin{figure}[t]
\centering\includegraphics{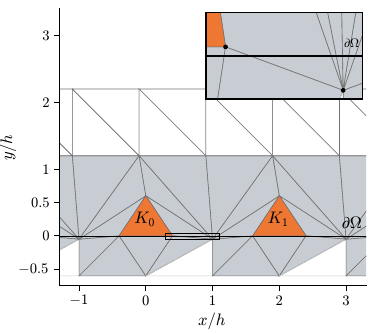}
\caption{The mesh of Example~\ref{prob:smooth}, in units of $h$: cut elements grey,
enclosed free elements orange, other free elements white, $\partial\Omega$ black. The strip along $\partial\Omega$, periods
$j = 0, 1$; the inset magnifies the box, with $y$ stretched.}
\label{fig:smooth}
\end{figure}

\begin{example}[{\bf Rounded rectangle}]\label{prob:smooth}
$\Omega$ is the rectangle $(-1,1) \times (0, \tfrac12)$ with its corners rounded with radius
$\tfrac1{10}$. Along $y = 0$, $|x| \le \tfrac12$, the mesh is the pattern of Figure~\ref{fig:smooth}, scaled by $h$,
repeated with period $2h$ and translated by $\tfrac{h}{100}$ into $\Omega$; it extends to a
conforming mesh with $\sigma$ and $\kappa$ independent of $h$. Each triangle $K_j$ of the
pattern is uncut, and every other element with a vertex in common with it has a vertex below
$\partial\Omega$.
\end{example}

\begin{prop}[{\bf \ref{ass:chain} fails for a smooth boundary}]\label{ex:smooth}
Let $\Omega$ and the mesh be those of Example~\ref{prob:smooth}, and let the cut elements be
constrained. Then Assumption~\ref{ass:chain} fails, for every reading map. Moreover, with
$u = 1$ on the $K_j$ and $u = 0$ on the other free elements, $\nabla E_h u = 0$ on
$\Omega_h^{\mcF}$ and $\| \nabla E_h u \|^2_{\Omega_h} \geq c\,h^{-1}$.
\end{prop}

\begin{proof}
By Example~\ref{prob:smooth}, $K_j$ is free and shares no vertex with any other free element.
A cut element in Figure~\ref{fig:smooth} has a free node in $K_j$ and one in a free element
above the strip, which gives the first claim. Since $E_h u = u$ on the free elements,
$\nabla E_h u = 0$ there, while $E_h u$ drops from $1$ to $0$ across one layer of cut elements
along $|x| \le \tfrac12$, which gives the bound.
\end{proof}

\begin{figure}[t]
\centering\includegraphics{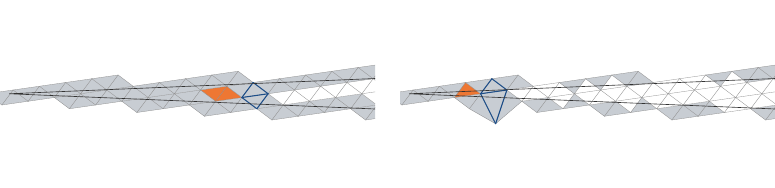}
\caption{The apex of the wedge of Example~\ref{prob:wedge} in the appendix: constrained elements grey, enclosed elements orange, other free elements white; $\partial\Omega$ black. Left: $\theta = 1$, with a non-obtuse mesh. Right: $\theta = \tfrac13$, with a non-obtuse active mesh; the orange element has $0.49$ of its area in $\Omega$, and the two elements with blue edges $0.31$ and $0.23$ of theirs. Blue edges: two constrained elements with free nodes both in an orange and in a white element.}
\label{fig:wedge}
\end{figure}

\noindent Likewise, enclosed elements may occur on domains where the interior ball condition does not hold, such as a polygon (Figure~\ref{fig:wedge}), also on non-obtuse meshes, whereby Assumption~\ref{ass:chain} and the stability of the extension in the $H^1$ seminorm fail (Proposition~\ref{ex:polygon} in Appendix~\ref{app:chain}).

In extension methods, a natural remedy is to also constrain free elements that are surrounded by constrained ones. Constraining the enclosed elements is, however, not sufficient in three dimensions: along a convex edge, a row of free elements of fixed metric length may be surrounded by cut elements except at one end or both. Chains of free elements to deep elements then exist, but their length grows as $h \to 0$, so there is no $N$ independent of $h$ such that the free elements reach the deep elements in $N$ steps. We therefore constrain, in addition to the enclosed elements, the elements joined to the deep elements only by long chains, as in the following corollary of Theorem~\ref{lem:chain}.

\begin{cor}[{\bf The chain condition by constraining enough elements}]\label{cor:depthN}
Let the mesh be quasi-uniform, let $N \geq 0$, let $\mcE_h^0$ be a set of cut elements containing the $\theta$-lean ones, and let the constrained elements be those of $\mcE_h^0$ together with the elements outside $\mcE_h^0$ not joined to a deep element by a chain of at most $N + 1$ elements outside $\mcE_h^0$, consecutive elements sharing a vertex. Then the free elements reach the deep elements in $N$ steps, and for $h_{\max}$ small enough, depending on $\Omega$, $C_A$ and $N$, every reading map satisfying Assumption~\ref{ass:local} satisfies Assumption~\ref{ass:chain}, with $N_0$ depending only on $\Omega$, $N$, $C_A$, $\kappa$ and $\sigma$.
\end{cor}

\begin{proof}
The elements of $\mcE_h^0$ are cut, hence in the band, so every deep element lies outside $\mcE_h^0$ and, being a chain of one element, is free. Let $M_0, \dots, M_J$, $J \leq N$, be a chain outside $\mcE_h^0$ from a free element $M_0$ to a deep element $M_J$. Each $M_l$ is joined to $M_J$ by the chain $M_l, \dots, M_J$, so it is free. The free elements thus reach the deep elements in $N$ steps, and the corollary follows from Theorem~\ref{lem:chain}.
\end{proof}

In the corollary, elements are constrained according to the length of their chains to the deep elements. With $N = 0$ the whole band of width $2h_{\max}$ along $\partial\Omega$ is constrained. As $N$ grows the constrained set shrinks, but it always contains the enclosed elements.  The question is then how to choose $N$ in practice. To that end we need to take into account that the construction of chains through deep elements is sufficient for the proofs but not necessary: the shortest chains between the reading elements need not pass through deep elements and may consist of free elements close to the boundary.  A small $N$ may thus constrain more elements than needed and increase the reading distance $C_A$ (Section~\ref{sec:k9-N}). Since the length $N_0$ of the chains of Assumption~\ref{ass:chain} can be computed on the mesh at hand (Section~\ref{sec:k9-cert}), we may in practice constrain, besides $\mcE_h^0$, only the enclosed elements and compute $N_0$ on each mesh. If $N_0$ grows from one mesh to the next, as may happen when a row of free elements along a convex edge is surrounded by constrained elements, we compute on the previous mesh the shortest chains from the free elements to the deep elements and let $N + 1$ be the length of the longest of them. The corollary is then applied with this $N$ on the finer meshes.

\section{The reading map and local kernel conditions: two cut-robust methods}\label{sec:twospaces}

A method of the form \eqref{eq:fem}, with the constrained pair of Section~\ref{sec:spaces}, is
specified by four choices: the constrained elements of each field (Definition~\ref{def:free}),
the reading maps (Definition~\ref{def:Eh}), the polynomial degrees, and the elements that
carry bubbles (Definition~\ref{def:extendedpair}). This section defines two methods, (B) and
(V), based on the Taylor--Hood pair, and verifies Assumptions~\ref{ass:local}
and~\ref{ass:localkernel} for them; Theorem~\ref{cor:methods} combines the verification with the
sufficient conditions of Section~\ref{sec:chain}.

Assumption~\ref{ass:localkernel} is verified below using edge functions as in \cite{BBF08}. The argument on a fitted mesh runs as
follows. Let $e$ be an edge of a
pressure-free element $M$, with unit tangent $t_e$, and $\varphi_e$ the product of the
barycentric coordinates of its endpoints. For $q \in Q_h^E$ the derivative $\partial_{t_e} q$
is continuous across the faces containing $e$, so $v = \varphi_e \, \partial_{t_e} q \, t_e$ is
a continuous piecewise polynomial of degree $k+1$, supported in the elements containing $e$,
with $b(v,q) = \| \varphi_e^{1/2} \partial_{t_e} q \|_\Omega^2$; since the edges of $M$ span
$\IR^d$, these functions control $\nabla q$ on $M$. 

The extension breaks this argument in two
ways. If an element containing $e$ is a velocity reading element, the nodes that read from it
take their values from $v$ there, and the constrained function with the free values of $v$ is
no longer supported near $e$. If an element containing $e$ is velocity-constrained and
$k \geq 2$, $v$ need not vanish at its constrained nodes; for $k = 1$ it vanishes at every node
except the midpoint of $e$, which is free. A reading that uses only vertex values removes the
first obstruction, since $v$ vanishes at the vertices. Bubbles on the elements concerned remove
both, $\nabla q$ being tested there by the bubbles instead. 

\begin{defn}[{\bf Method (B)}]\label{def:methods}
\emph{Constrained elements.} The velocity is constrained on the $\theta$-lean elements;
the pressure is constrained on a set that contains them and no deep element.

\emph{Reading maps.} A constrained node $x_i$ of either field is read by
\emph{element reading}: $(E_h v)(x_i) = v|_{K_i}(x_i)$, with $K_i$ a nearest free element.

\emph{Degrees.} The pair is $P_{k+1}$--$P_k$, $k \geq 1$.

\emph{Bubbles.} $B_K = \varphi_K w_K \, [P_{k-1}]^d$, where $\varphi_K$ is the
product of the barycentric coordinates of $K$, and $w_K$ the product of
$|\lambda(x) - \lambda(x_j)|^2$ over the interior nodes $x_j$ of $V_{h,k+1}$ in $K$, $\lambda$
the vector of barycentric coordinates ($w_K = 1$ if there are none), with the basis
$\varphi_K w_K \psi_j e_c$, $\psi_j$ the Lagrange basis of $P_{k-1}(K)$ and $e_c$ the unit
vectors. The bubbles are applied on
the set $\mcB$ of pressure-free elements $K$ that are velocity reading elements or share an edge with
one, or, for $k \geq 2$, share an edge with a velocity-constrained element.
\end{defn}

A bubble-free extension method for
the $P_2$--$P_1$ Taylor--Hood pair is obtained by reading a constrained velocity node from a quadratic
polynomial fitted by least squares to the values of $v$ at the vertices of free elements near
the node. A quadratic has $6$ coefficients in $d = 2$ and $10$ in $d = 3$, so the fit needs
the vertices of several free elements that  do not all lie on a
quadric. To avoid an extra parameter in the definition of the method the
vertices are chosen by minimizing an error indicator. Namely, for a constrained velocity node
$x_i$, let layer $0$ consist of the elements containing $x_i$ and layer $j+1$ of the elements
sharing a face with layer $j$, let $Y^\nu$ be the set of vertices of the free elements
within $\nu$ layers, and let $p_\nu$ be the least-squares quadratic fit to the values $v(y)$,
$y \in Y^\nu$, so that $p_\nu(x_i) = \sum_{y \in Y^\nu} c_y v(y)$ when the fit is unique.
The fit has an error of order $\delta_\nu^3$, amplified by at most $\Lambda_\nu$, and the number of layers is
\begin{equation}\label{eq:nu}
\nu_i = \arg\min_{\nu \geq 0} \, \Lambda_\nu (h_i + \delta_\nu)^3 , \qquad
\Lambda_\nu = \sum_{y \in Y^\nu} |c_y| , \quad
\delta_\nu = \max_{y \in Y^\nu} |y - x_i| ,
\end{equation}
with $\Lambda_\nu = \infty$ if the fit is not unique, $h_i$ the largest diameter of the
elements containing $x_i$, and the smallest minimizer if there are several. The term $h_i$
makes the indicator at least $\Lambda_\nu h_i^3$, which Lemma~\ref{lem:readingmap} uses.

\begin{defn}[{\bf Method (V)}]\label{def:methodV}
\emph{Constrained elements.} As in Definition~\ref{def:methods}.

\emph{Reading maps.} The pressure is read by element reading. A constrained velocity node
$x_i$ is read by \emph{vertex reading}: $(E_h v)(x_i) = p_{\nu_i}(x_i)$, with $\nu_i$ given by
\eqref{eq:nu}; the reading set consists of the free elements within $\nu_i$ layers of $x_i$.

\emph{Degrees.} The pair is $P_2$--$P_1$.

\emph{Bubbles.} None.
\end{defn}

The main result for the two methods is Theorem~\ref{cor:methods} below.
The proof is given at the end of this section, after the lemmas needed to verify
Assumptions~\ref{ass:local} and~\ref{ass:localkernel}.

\begin{thm}[{\bf Methods (B) and (V)}]\label{cor:methods}
Let the mesh be quasi-uniform, let $k \geq 1$ for method (B) and $k = 1$ for method (V),
and assume one of the following:
\begin{parts}[label=(\roman*)]
\item $\Omega$ satisfies the interior ball condition, the mesh is non-obtuse, and the pressure is constrained on the
$\theta$-lean elements;
\item for a fixed $N \geq 0$, the pressure is constrained as in Corollary~\ref{cor:depthN},
with $\mcE_h^0$ the $\theta$-lean elements.
\end{parts}
Then for $h_{\max}$ small enough, depending on $\Omega$, $\kappa$, $\sigma$, $\theta$ and, in
case (ii), $N$, methods (B) and (V) have a Fortin operator, uniformly in the position of
$\partial\Omega$, and
\[
\tn u - u_h \tn_h + \| p - p_h \|_\Omega \leq C h_{\max}^{k+1} \bigl( \| u \|_{H^{k+2}(\Omega)}
+ \| p \|_{H^{k+1}(\Omega)} \bigr) ,
\]
for the solution $(u,p)$ of the Stokes problem with $u \in [H^{k+2}(\Omega)]^d$ and
$p \in H^{k+1}(\Omega) \cap L^2_0(\Omega)$.
\end{thm}

We now proceed to verify the local kernel condition and the reading maps needed for the proof of Theorem~\ref{cor:methods}.

\begin{lem}[{\bf Local kernel condition}]\label{lem:localkernel}
In methods (B) and (V), Assumption~\ref{ass:localkernel} holds with $R = 1$.
\end{lem}

\begin{proof}
Let $M \in \Fp$ and $q \in Q_h^E$. If $\nabla q = 0$ on $M$, \eqref{eq:localkernel} holds
since $V_M$ is a linear space, non-zero by the functions $v$ below with $q$ linear. Otherwise it suffices to find
$v \in V_M \setminus \{0\}$ with
\begin{equation}\label{eq:lk-edge}
\| \nabla q \|_M \, \| v \|_{\Omega_h} \leq C \, b(v,q) ,
\end{equation}
$C$ depending only on $d$, $k$, $\sigma$ and $\theta$, which gives \eqref{eq:localkernel} with
$\beta_0 = 1/C$. We first note two inequalities on a $\theta$-fat element $T$ for a weight $\omega$ that is
either $\varphi_e$, $e$ an edge of $T$, or $\varphi_T w_T$. Since $0 \leq \omega \leq \| \omega \|_{L^\infty(T)}$
on $T$, Lemma~\ref{lem:remez}, applied to each component of $\omega p$, gives, for
$p \in [P_{k-1}(T)]^l$, $l \in \{1, d\}$,
\begin{equation}\label{eq:lk-weight}
\| \omega p \|_T^2 \leq C \, \| \omega p \|_{T \cap \Omega}^2
\leq C \, \| \omega \|_{L^\infty(T)} \int_{T \cap \Omega} \omega \, |p|^2 .
\end{equation}
Further, $\varphi_e > 0$ and $\varphi_T w_T > 0$ in the interior of $T$, away from the
nodes $x_j$. As $\varphi_e$ and $\varphi_T w_T$ are invariant under affine maps, equivalence of
norms on the reference element and scaling give
\begin{equation}\label{eq:lk-equiv}
\| \omega \|_{L^\infty(T)} \, \| p \|_T \leq C \| \omega p \|_T .
\end{equation}
By Definitions~\ref{def:free} and~\ref{def:methods}, $M$ is velocity-free, the pressure being
constrained on a larger set, and $M$ and every velocity-free element are $\theta$-fat.

Assume first that $M \notin \mcB$, as for every $M$ in method (V). For an edge $e$ of $M$ let
$\mcT_e$ be the elements containing $e$ and $v_e = \varphi_e \, \partial_{t_e} q \, t_e$, and
$v = \sum_e v_e$ over the edges of $M$. We first show that $v_e \in V_M$. In method (B), by
the definition of $\mcB$, no element of $\mcT_e$ is a velocity reading element, so
$\ell_i(v_e) = 0$, and for $k \geq 2$ all are velocity-free, so $v_e$ is nonzero only at free nodes. In method (V), $k = 1$, and $\ell_i(v_e) = 0$ since
the reading uses only vertex values, where $v_e$ vanishes. For $k = 1$, in either method,
$v_e$ is nonzero only at the midpoint of $e$, a free node of $M$. Hence
$E_h v_e = v_e$ by \eqref{eq:Eh-def}, and $v_e \in V_M$ with $R = 1$, every element of
$\mcT_e$ sharing a vertex with $M$.

Next we bound $\nabla q$ by $b(v,q)$. With $t_j$ the unit tangent of the edge
$[z_0, z_j]$ of $M$ and $\lambda_j$ the barycentric coordinate at $z_j$,
$\nabla q = \sum_{j=1}^d |z_j - z_0| \, (\partial_{t_j} q) \nabla \lambda_j$ on $M$, where
$|z_j - z_0| \, |\nabla \lambda_j| \leq C$ by shape regularity. Hence, by \eqref{eq:lk-equiv}
and \eqref{eq:lk-weight} with $\omega = \varphi_e$ and $T = M$, and since
$b(v_e,q) = \| \varphi_e^{1/2} \partial_{t_e} q \|_\Omega^2
\geq \| \varphi_e^{1/2} \partial_{t_e} q \|_{M \cap \Omega}^2$,
\begin{equation}\label{eq:lk-sum}
\| \nabla q \|_M^2 \leq C \sum_e \| \partial_{t_e} q \|_M^2
\leq C \sum_e b(v_e,q) = C \, b(v,q) ,
\end{equation}
so that $v \neq 0$. It remains to bound $\| v \|_{\Omega_h}$.
For $k \geq 2$ every $T \in \mcT_e$ is velocity-free, hence $\theta$-fat, and
\eqref{eq:lk-weight}, summed over $\mcT_e$, gives
$\| v_e \|_{\Omega_h}^2 \leq C \, b(v_e,q)$. For $k = 1$, $\partial_{t_e} q$ is
constant on the union of $\mcT_e$, $q$ being linear on each element and continuous along
$e$, whose measure is at most $C |M|$ by shape regularity and
\eqref{eq:S3}, so that $\| v_e \|_{\Omega_h}^2 \leq C \| \partial_{t_e} q \|_M^2
\leq C \, b(v_e,q)$ as in \eqref{eq:lk-sum}. Summing over the edges,
\eqref{eq:lk-sum} gives \eqref{eq:lk-edge}.

If $M \in \mcB$, let instead $v = \varphi_M w_M \nabla q|_M \in B_M$. Then $v \in V_M$,
$v \neq 0$ since $\varphi_M w_M > 0$ almost everywhere on $M$, and
$b(v,q) = \int_{M \cap \Omega} \varphi_M w_M |\nabla q|^2$, so that
\eqref{eq:lk-equiv} and \eqref{eq:lk-weight} with $\omega = \varphi_M w_M$ and $T = M$ give
$\| \nabla q \|_M \| v \|_{\Omega_h} \leq C \| \varphi_M w_M \|_{L^\infty(M)}^{-1} \| v \|_M^2
\leq C \, b(v,q)$, which is \eqref{eq:lk-edge}.
\end{proof}

Finally, we turn to the verification of Assumption~\ref{ass:local}.
\begin{lem}[{\bf Reading maps}]\label{lem:readingmap}
Let the mesh be quasi-uniform and $h_{\max} \leq h_0$, with $h_0$ depending only on $\Omega$. In methods (B) and (V) the numbers $\nu_i$ exist and the
reading maps of the velocity and the pressure satisfy Assumption~\ref{ass:local}.
\end{lem}

\begin{proofidea}[Appendix~\ref{app:readingmap}]
A ball of radius proportional to $h_{\max}$ is moved from the boundary point nearest to a constrained node into $\Omega$, in the direction of a local chart; it lies in $\Omega$ and meets only deep, hence free, elements, within a bounded number of layers of the node. The element reading takes such an element, and for the vertex reading the vertices near the ball bound the weights of the fit.
\end{proofidea}

\begin{proof}[Proof of Theorem~\ref{cor:methods}]
Lemma~\ref{lem:readingmap} gives Assumption~\ref{ass:local} for both spaces, with $C_A$
depending only on $\Omega$, $\kappa$ and $\sigma$, and Lemma~\ref{lem:localkernel} gives
Assumption~\ref{ass:localkernel}. 

In cases (i) and (ii), Theorem~\ref{thm:nodetached} and Corollary~\ref{cor:depthN}, respectively, give Assumption~\ref{ass:chain} for the reading map of the pressure.

 Since every
$x_0 \in \partial\Omega$ has a chart of radius $r$ with Lipschitz constant at most $L$,
and $h(x_0) \leq C h_{\max}$ by shape regularity, Assumption~\ref{ass:chainprime} holds for the velocity when $h_{\max}$ is small enough. Theorem~\ref{thm:fortinM} then gives the Fortin operator, and
Theorem~\ref{thm:main-convergence} the bound \eqref{eq:main-convergence}. By quasi-uniformity
and \eqref{eq:S3}, every point lies in boundedly many of the balls $O_T$, so the right-hand
side of \eqref{eq:main-convergence} is at most
$C h_{\max}^{k+1} \bigl( \| E^{\mathrm{S}} u \|_{H^{k+2}(\IR^d)}
+ \| E^{\mathrm{S}} p \|_{H^{k+1}(\IR^d)} \bigr)$, and the boundedness of the Stein extension
gives the estimate.
\end{proof}

\section{Numerical experiments}\label{sec:numerics}

In this section we test methods (B) and (V) of Definitions~\ref{def:methods}
and~\ref{def:methodV}, with the pressure constrained on the same elements as the velocity, except in Section~\ref{sec:k9-N}.
In all computations $h$ was the grid step of the background
mesh, and, except on Problem~\ref{prob:bread}, all integrals over cut elements were
computed exactly. The inf-sup constant $\beta_h$ was computed from the Schur complement against
the pressure mass matrix, in the norms of Corollary~\ref{thm:mainpatch}, and the condition
number $\chi_h$ was that of the matrix of
Theorem~\ref{thm:condition} in the nodal basis.

\begin{figure}[t]
\noindent\includegraphics{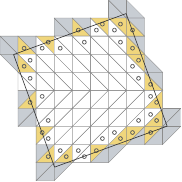}\hfill\includegraphics{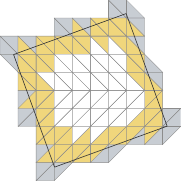}\hfill
\includegraphics{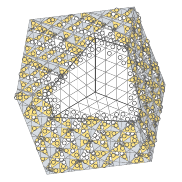}\hfill\includegraphics{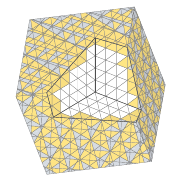}
\caption{From the left: Problem~\ref{prob:square}, $n_x = 20$, with (B) and with (V);
Problem~\ref{prob:cube}, $n = 16$, the octant $x, y, z > 0$ removed, with (B) and with (V);
$\theta = 1/3$. Grey: constrained elements; sand: the reading elements of the velocity; white:
free elements; rings: elements with a bubble in (B).}
\label{fig:natmetod}
\end{figure}

\subsection{Convergence, inf-sup constant and condition number}\label{sec:k9-konv}

\begin{problem}[{\bf Rotated square}]\label{prob:square}
$\Omega$ is the square of side $0.6$ centred at $c = (0.095, 0.1)$ and rotated by $20^\circ$
about $c$. The exact solution is $u = (20 x y^3, 5 x^4 - 5 y^4)$, $p = 100 (x^5 - y^5)$. The
background mesh consists of $n_x \times n_x$ squares of side $h = 1.81/n_x$ split into
triangles along one diagonal, covering $c + [-n_x h/2, n_x h/2]^2$, so that $c$ is a mesh node.
\end{problem}

\begin{problem}[{\bf Rotated cube}]\label{prob:cube}
$\Omega$ is the cube of side $0.5$ centred at $(0.0113, -0.0167, 0.0071)$ and rotated by
$36^\circ$ about the axis through its centre in the direction $(1, 2, 3)/\sqrt{14}$; the
background mesh is the Kuhn triangulation of $[-\tfrac12, \tfrac12]^3$ partitioned into $n^3$
cubes. The exact solution is $u = \nabla \times \psi$,
$\psi = (e^x \sin \pi y \sin \pi z, \, e^y \sin \pi z \sin \pi x, \, e^z \sin \pi x \sin \pi y)$,
$p = \cos \pi x \sin \pi y + z^2$.
\end{problem}

\begin{figure}[t]
\noindent\includegraphics{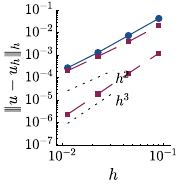}\hfill\includegraphics{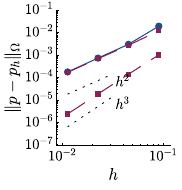}\hfill
\includegraphics{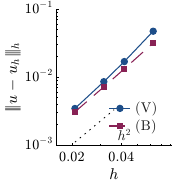}\hfill\includegraphics{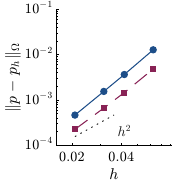}
\caption{The errors $\tn u - u_h \tn_h$ and $\| p - p_h \|_\Omega$ against $h$, $\theta = 1/3$.
Left pair: Problem~\ref{prob:square}, methods (B) (dashed, squares) and (V) (solid, circles),
$P_2$--$P_1$, and $P_3$--$P_2$ with (B), the lower dashed curve. Right pair:
Problem~\ref{prob:cube}, (B) and (V), $P_2$--$P_1$. Dotted: $h^2$ and, on the left, $h^3$.}
\label{fig:konv2}
\end{figure}

\noindent The coarsest meshes of Problems~\ref{prob:square} and~\ref{prob:cube} are shown in Figure~\ref{fig:natmetod}. We chose $\theta = 1/3$ and return to this choice
in Section~\ref{sec:k9-theta}.
Neither domain satisfies the interior ball condition, so we refer to case (ii) of Theorem~\ref{cor:methods}. In the computations the free elements reached the deep elements in $5$ steps on every mesh of Problem~\ref{prob:square} and in $8$ steps on every mesh of Problem~\ref{prob:cube}, so that with $N = 10$ the constrained elements of case (ii) were the $\theta$-lean cut elements.
The penalty parameter was $\gamma = 100$ for $P_2$--$P_1$ and $\gamma = 715$ for $P_3$--$P_2$, which satisfies $\gamma \geq 2 C_I$, Proposition~\ref{prop:discrete}(b), with the constant $C_I$ of \eqref{eq:CNbound} measured at $\theta = 1/3$.
As expected
(Figure~\ref{fig:konv2}), we obtained order $k + 1$ in $\tn u - u_h \tn_h$ and in $\| p - p_h \|_\Omega$, in two and three dimensions.

To control the cuts, we then placed the square of Problem~\ref{prob:square} aligned with the mesh, its sides at the distance $th$ from grid lines, $0 < t < 1$, and varied $t$ on three meshes.

\begin{figure}[t]
\noindent\includegraphics{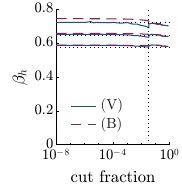}\hfill\includegraphics{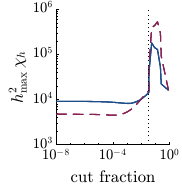}\hfill
\includegraphics{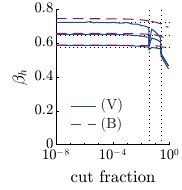}\hfill\includegraphics{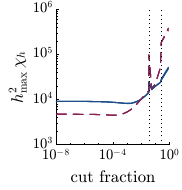}
\caption{The square of Problem~\ref{prob:square} aligned with the mesh, its sides at the distance $th$ from grid lines:
$\beta_h$ (from the top $n_x = 20$, $40$, $80$; dotted horizontal: the fitted mesh) and
$h_{\max}^2\,\chi_h$ (the three meshes coincide) against the smallest cut fraction, with
$\theta = 1/3$ (the two on the left) and $\theta = 1$ (the two on the right). Dotted vertical:
the fraction $0.034$, and for $\theta = 1$ also $0.25$, discussed in the text.}
\label{fig:betasvep}
\end{figure}

In the computations (Figure~\ref{fig:betasvep}), $\beta_h$ and $h_{\max}^2\,\chi_h$ varied with
the position of the square and jumped at the same fractions on all three meshes where the constrained or the reading elements changed as $t$ varied. With
$\theta = 1/3$ this was where the first cut elements with a part of their volume in $\Omega$
above $\theta$, and hence free, appeared (the dotted line at $0.034$), and with $\theta = 1$
where the corners of the square cut two more elements (the dotted lines at $0.034$ and
$0.25$). Despite the jumps, $\beta_h$ stayed bounded
below and $h_{\max}^2\,\chi_h$ bounded above as $h$ decreased, also for the smallest cut
fractions, as the theory states.

\subsection{The threshold \texorpdfstring{$\theta$}{theta}}\label{sec:k9-theta}

The threshold $\theta$ of Definition~\ref{def:free} is a parameter to be chosen. We expect the
condition number to increase as $\theta$ tends to zero, since the penalty parameter then has to grow, or the matrix may become singular. On the other hand, we expect the error to grow, but only by a bounded factor, as
$\theta$ tends to one, since elements with large parts in $\Omega$ are then constrained and their
values extrapolated from reading elements farther away. Moreover, a threshold below one eases the
choice of reading map: the fat cut elements are then free and may serve as reading elements, which
shortens the reading distance, and fewer free elements are cut off from the rest by constrained
ones, so that fewer elements are enclosed.

We solved Problem~\ref{prob:square} on the fixed mesh $n_x = 40$. We chose $\gamma = 4 C_I(\theta)$, $C_I(\theta)$ the largest value of the constant of
\eqref{eq:CNbound} computed, as a generalized eigenvalue as in \cite{GS02}, on a set of positions of the square with
prescribed cut fractions, and likewise on the
fitted mesh used for reference. We
report $\chi_D$, the condition number of the matrix scaled symmetrically by its diagonal,
since a solver applies at least this scaling.

\begin{figure}[t]
\noindent\includegraphics{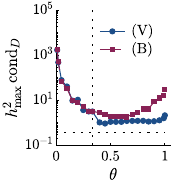}\hfill\includegraphics{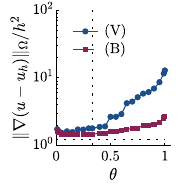}\hfill
\includegraphics{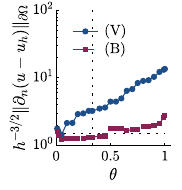}\hfill\includegraphics{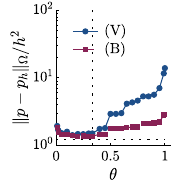}
\caption{From the left: the condition number of the diagonally scaled matrix, times
$h_{\max}^2$, and the errors $\| \nabla ( u - u_h ) \|_\Omega$,
$\| h^{1/2} \nabla_n ( u - u_h ) \|_{\partial\Omega}$ and $\| p - p_h \|_\Omega$, divided by
$h^2$, against $\theta$. Dotted horizontal: the fitted mesh, rotated likewise; dotted vertical:
$\theta = 1/3$.}
\label{fig:theta2}
\end{figure}

The computations (Figure~\ref{fig:theta2}) confirmed the trade-off expected above: any choice of
$\theta$ between $0.1$ and $1$ was feasible, and around $\theta = 1/3$ both the condition
number and the error were close to their smallest values. This supports the choice $\theta = 1/3$ made
above. We also note in Figure~\ref{fig:theta2} that the error constant of (V), with its wider reading sets,
was larger than that of (B), as expected, by a factor of about $5$ in both errors at $\theta = 1$
against $1.2$ in the velocity and $1.1$ in the pressure at $\theta = 1/3$.

\subsection{The chain condition}\label{sec:k9-N}

We now test what happens when Assumption~\ref{ass:chain} fails, as it does when every cut element is constrained, $\theta = 1$, on the meshes of Example~\ref{prob:smooth} and on the left mesh of Example~\ref{prob:wedge} (Propositions~\ref{ex:smooth} and~\ref{ex:polygon}).
To fulfil the assumption of exact integration, we replaced the rounded rectangle by a rectangle.

\begin{problem}[{\bf Rectangle}]\label{prob:rect}
$\Omega$ is the rectangle $(-1,1) \times (0,\tfrac12)$, and the background meshes are those of
Example~\ref{prob:smooth}. The exact solution is
$u = (-3 \sin 2x \sin 3y, -2 \cos 2x \cos 3y)$, $p = \sin 3x \cos 2y$.
\end{problem}

\begin{problem}[{\bf Wedge}]\label{prob:wedgecomp}
$\Omega$ and the background meshes are the wedge and the left mesh of Example~\ref{prob:wedge}. The exact solution is
that of Problem~\ref{prob:square} with $y$ replaced by $y - 1/2$, which then does not vanish
at the apex.
\end{problem}

\begin{figure}[t]
\centering
\includegraphics{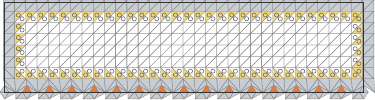}\hfill
\begin{minipage}[b]{6.35cm}\includegraphics{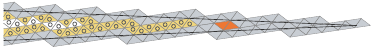}\end{minipage}
\caption{The computed meshes of Problems~\ref{prob:rect} and~\ref{prob:wedgecomp}, $\theta = 1$,
method (B): constrained elements grey, reading elements sand, free elements white, enclosed
free elements orange, $\partial\Omega$ black. Left: Problem~\ref{prob:rect}, $h = 1/16$.
Right: the apex of Problem~\ref{prob:wedgecomp}, $h = 4^{-4}$.}
\label{fig:natex}
\end{figure}

\noindent We solved both problems with the enclosed elements free and with them constrained for the pressure alone, the latter as in case (ii) of Theorem~\ref{cor:methods} with the values of $N$ in Table~\ref{tab:kedja}. The enclosed elements are shown in Figure~\ref{fig:natex}.

\begin{figure}[t]
\centering
\includegraphics{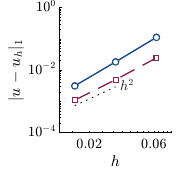}\hfill\includegraphics{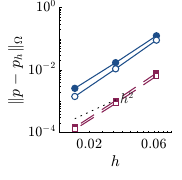}\hfill
\includegraphics{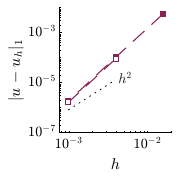}\hfill\includegraphics{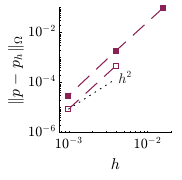}\\[2pt]
\includegraphics{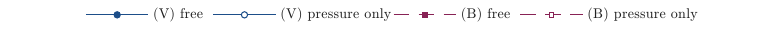}
\caption{The errors $\| \nabla (u - u_h) \|_\Omega$ and $\| p - p_h \|_\Omega$ against $h$, $\theta = 1$, with the
enclosed elements free and constrained for the pressure alone. Left pair: Problem~\ref{prob:rect}, methods (B) and
(V). Right pair: Problem~\ref{prob:wedgecomp}, method (B). Dotted: $h^2$.}
\label{fig:kedja}
\end{figure}

With the enclosed elements free, Assumption~\ref{ass:chain} fails, yet in the computations the errors converged at the same rate,
Figure~\ref{fig:kedja}. The extension is then not $H^1$-stable (Propositions~\ref{ex:smooth} and~\ref{ex:polygon}); whether a chain condition is necessary for inf-sup stability is open.

\begin{table}[t]
\centering
\setlength{\tabcolsep}{4pt}
\begin{tabular*}{\textwidth}{@{\extracolsep{\fill}}llcccc@{}}
\toprule
 & also constrained & $N$ (Def.~\ref{def:detached}) & $N_0$ (\ref{ass:chain}) & $\beta_h$ & $\chi_D$ \\
\midrule
Problem~\ref{prob:rect} & none & $\infty$ & -- & 0.230 & $2.5 \cdot 10^4$ \\
$h = 1/64$ & enclosed, pressure & 5 & 3 & 0.230 & $2.5 \cdot 10^4$ \\
\midrule
Problem~\ref{prob:wedgecomp} & none & $\infty$ & -- & 0.046 & $5.3 \cdot 10^5$ \\
$h = 4^{-4}$ & enclosed, pressure & 43 & 4 & 0.046 & $1.1 \cdot 10^6$ \\
 & not within 10 steps, pressure & 10 & 4 & 0.047 & $2.5 \cdot 10^6$ \\
\bottomrule
\end{tabular*}
\caption{Problems~\ref{prob:rect} and~\ref{prob:wedgecomp}, method (B), $\theta = 1$: for the
pressure, the smallest $N$ such that the free elements reach the deep elements in $N$ steps ($\infty$: none) and the chain
length $N_0$ (--: the assumption fails); the inf-sup constant $\beta_h$ and the condition
number $\chi_D$, with the cut elements constrained and, in addition, for the pressure, the
enclosed elements or the elements that do not reach a deep element in $10$ steps.}
\label{tab:kedja}
\end{table}

With the enclosed elements constrained for the pressure, the velocity errors were about the same and the pressure errors smaller, by a factor of about $4$ on Problem~\ref{prob:wedgecomp}; $\beta_h$ was unchanged, and
$\chi_D$ doubled on Problem~\ref{prob:wedgecomp} at the mesh size of Table~\ref{tab:kedja}. On Problem~\ref{prob:wedgecomp}, Assumption~\ref{ass:chain} then held
for the pressure with $N_0 = 4$, while its free elements reached the deep elements in $43$ steps, on
$h = 4^{-4}$ and $4^{-5}$ alike: the chains of Assumption~\ref{ass:chain} did not pass through the deep elements, as discussed after Corollary~\ref{cor:depthN}.
On Problem~\ref{prob:wedgecomp}, $h = 4^{-4}$, constraining for the pressure the elements that do not
reach a deep element in $N = 10$ steps, as in case (ii) of Theorem~\ref{cor:methods}, instead raised the
errors by factors of about $4$ in the velocity and $6$ in the pressure, against the enclosed
elements free, as the reading distance $C_A$ rose from $8$ to $39$.

In these computations, constraining the enclosed elements for the pressure gave Assumption~\ref{ass:chain} without raising the errors, whereas constraining with a small $N$ raised them. We therefore recommend constraining the $\theta$-lean cut elements and, for the pressure only, the enclosed elements, and computing $N_0$ on each mesh as in Section~\ref{sec:k9-cert}; should $N_0$ grow as the mesh is refined, $N$ is chosen as described after Corollary~\ref{cor:depthN}.

\subsection{A practical test}\label{sec:k9-cert}

On a given mesh the constants $C_A$, $C_U$ and $N_0$ of Assumptions~\ref{ass:local}
and~\ref{ass:chain} can be computed from the reading map and the free elements, and $\beta_0$ of
Assumption~\ref{ass:localkernel} as the smallest of the local constants
$\beta_M = \inf_{q \in Q_h^E} \sup_{v \in V_M} b(v,q) / (\| v \|_{\Omega_h} \| \nabla q \|_M)$,
each a generalized eigenvalue problem on $\omega_R(M)$.
We may use this to check whether $C_A$, $C_U$ and $N_0$ increase, or $\beta_0$ decreases,
over a finite sequence of refined meshes. We did so for element
reading without bubbles, first on quasi-uniform meshes of a rotated cube, then on adaptively
refined meshes of a bread machine, which are not quasi-uniform.

On Problem~\ref{prob:cube}, with $n = 16$, $32$ and $64$ and $\theta = 1$ (Table~\ref{tab:kub}),
every cut element was constrained. Without the bubbles, $\beta_0$ with $R = 1$ was zero on
elements at the edges and corners of the cube, and the test held with $R = 2$; the velocity
error in the $H^1$ seminorm grew by about $1$ percent and the pressure error by at most $8$
percent.

\begin{table}[t]
\centering

\setlength{\tabcolsep}{4pt}
\begin{tabular*}{\textwidth}{@{\extracolsep{\fill}}rcccccccccc@{}}
\toprule
 & & & \multicolumn{2}{c}{$\beta_0$, $R = 1$} & \multicolumn{2}{c}{$\beta_0$, $R = 2$} &
 \multicolumn{2}{c}{$\beta_h$} & \multicolumn{2}{c}{$\| p - p_h \|_\Omega$} \\
\cmidrule(lr){4-5}\cmidrule(lr){6-7}\cmidrule(lr){8-9}\cmidrule(l){10-11}
$n$ & $C_A$ & $N_0$ & without & with & without & with & without & with & without & with \\
\midrule
16 & 1.29 & 6 & 0 & 0.77 & 0.61 & 1.31 & 0.230 & 0.234 & 0.0358 & 0.0336 \\
32 & 1.29 & 6 & 0 & 0.77 & 0.80 & 1.50 & 0.251 & 0.257 & 0.00359 & 0.00335 \\
64 & 1.29 & 6 & 0 & 0.77 & 0.67 & 1.20 & -- & -- & 0.00055 & 0.00051 \\
\bottomrule
\end{tabular*}
\caption{Problem~\ref{prob:cube}, $\theta = 1$: $C_A$, $N_0$, $\beta_0$ with $R = 1$ and $R = 2$, the inf-sup
constant $\beta_h$ and the pressure error $\| p - p_h \|_\Omega$, without and with the bubbles. --: not
computed.}
\label{tab:kub}
\end{table}

\begin{figure}[t]
\noindent\includegraphics{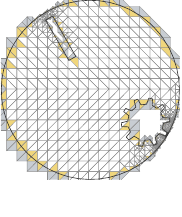}\hfill\includegraphics{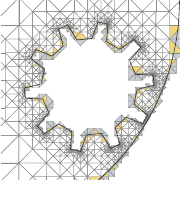}\hfill
\includegraphics{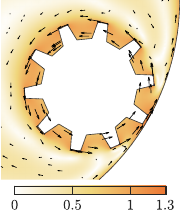}\hfill\includegraphics{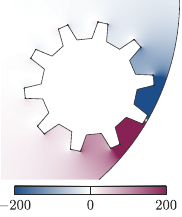}
\caption{Problem~\ref{prob:bread}, element reading without bubbles. From the left: the first mesh $D_0$ and the refined
mesh $D_1$ of Table~\ref{tab:brod} around the gear, colours as in Figure~\ref{fig:natmetod}; the speed $|u_h|$ with
the direction of $u_h$, and the pressure $p_h$, clipped at $\pm 200$, around the gear on the finest
mesh $D_5$.}
\label{fig:beta0}
\end{figure}

\begin{problem}[{\bf Bread machine}]\label{prob:bread}
$\Omega$ is the disc of radius $1$ less two bodies: a gear with ten trapezoidal teeth, root
radius $0.17 \cdot (3/11)/0.23$ and outer radius $3/11$, placed so that the gap between the
teeth and the wall is $0.01$, and a fixed rectangular blade of half-width $0.045$ along the ray
at $120^\circ$ from the $x$-axis, between the radii $0.45$ and $0.88$. Here $f = 0$, and $g$ is
the rigid motion of each boundary: the bowl rotates with angular velocity $1$ and the gear
with angular velocity $4$, both counterclockwise, and the blade is at rest. The quantity of
interest is the torque on the gear. In the computations the bowl is replaced by the polygon
where the $P_1$ interpolant of its level set function on the mesh is negative; the gear and
the blade are polygons. The background mesh consists of $20 \times 20$ squares of the box
$[-1.17, 1.13] \times [-1.14, 1.16]$ split into triangles, refined adaptively.
\end{problem}

On Problem~\ref{prob:bread} we computed on six meshes (Figure~\ref{fig:beta0}), with
$\theta = 1/3$, the first refined so that no element reached across the gap between the bowl and the gear or across the
blade, the others by D\"orfler marking on a residual estimator of Verf\"urth type with the Nitsche boundary term added. Only the $\theta$-lean cut elements
were constrained. In the
computations (Table~\ref{tab:brod}) $C_A$, $C_U$, $N_0$ and $\beta_0$ with $R = 1$ without the
bubbles did not grow while $h_{\min}$ fell by a factor of $1400$, and the torque without the
bubbles converged as the torque with them did.

In these computations element reading without bubbles thus passed the test on every mesh,
with $R = 2$ on the cube, and from $D_3$ on the torques without and with the bubbles agreed to four digits. Whether
Assumption~\ref{ass:localkernel} holds with some fixed $R$ for element reading without bubbles on
every mesh remains open. We take method (B) with bubbles as the default for practical purposes;
method (V) serves primarily as an example that one may construct subspaces of Taylor--Hood spaces by
extension from the interior that are inf-sup stable and optimal order convergent.

\begin{table}[t]
\centering
\setlength{\tabcolsep}{3pt}
\begin{tabular*}{\textwidth}{@{\extracolsep{\fill}}lrcccccccc@{}}
\toprule
 & elements & $h_{\min}$ & $C_A$ & $C_U$ & $N_0$ & \multicolumn{2}{c}{$\beta_0$} & \multicolumn{2}{c}{torque} \\
 & & & & & & no bubbles & bubbles & no bubbles & bubbles \\
\midrule
$D_0$ & 1\,317 & $2.5 \cdot 10^{-3}$ & 4 & 161, 9 & 11 & 0.36 & (0.43) & 11.98201 & (11.77357) \\
$D_1$ & 2\,737 & $6.4 \cdot 10^{-4}$ & 4 & 161, 9 & 12 & 0.27 & (0.36) & 11.24264 & (11.23214) \\
$D_2$ & 5\,637 & $7.9 \cdot 10^{-5}$ & 4 & 161, 9 & 6 & 0.29 & (0.32) & 11.20725 & (11.20649) \\
$D_3$ & 11\,653 & $1.4 \cdot 10^{-5}$ & 4 & 161, 9 & 9 & 0.27 & (0.31) & 11.20221 & (11.20207) \\
$D_4$ & 23\,298 & $3.5 \cdot 10^{-6}$ & 4 & 161, 9 & 5 & 0.29 & (0.33) & 11.20003 & (11.20000) \\
$D_5$ & 33\,600 & $1.8 \cdot 10^{-6}$ & 4 & 161, 9 & 5 & 0.27 & (0.33) & 11.19964 & (11.19963) \\
\bottomrule
\end{tabular*}
\caption{Problem~\ref{prob:bread} on the adaptively refined meshes $D_0$--$D_5$: the number of elements,
the smallest element size, $C_A$, $C_U$ for the velocity and the pressure, $N_0$, and $\beta_0$
with $R = 1$ and the torque on the gear, without the bubbles and, in parentheses, with them.}
\label{tab:brod}
\end{table}

\bmhead{Acknowledgements}
EB was supported in part by EPSRC grants EP/X042650/1 and EP/V050400/1. PH
was supported by the Swedish Research Council under grant 2022-03908. MGL was supported in
part by the Swedish Research Council under grants 2021-04925 and 2025-05562, the Knut and Alice
Wallenberg Foundation under grant KAW 2025.0277, and the Swedish Research Programme Essence.

\begin{appendices}

\section{The chain condition: proofs and an example}\label{app:chain}

The proofs here and in Appendix~\ref{app:readingmap} use the local charts of Section~\ref{sec:spaces}. Since $\Omega$ is a Lipschitz domain, $\partial\Omega$ is covered by finitely many charts, so they can be taken with $r_0 = r$ and $L_0 \leq L$, where $r > 0$ and $L$ depend only on $\Omega$. Two facts about them are used: a ball in $\Omega$ stays in $\Omega$ when moved in the direction $e_d$ of the chart, and the height above the graph bounds the distance to the boundary from below.

\begin{lem}[{\bf Balls in a chart}]\label{lem:chart}
Let $x_0 \in \partial\Omega$, take a local chart at $x_0$, in which $\partial\Omega$ is the
graph $y_d = \zeta(y')$, let $e_d$ be the unit vector in the direction of $y_d$, and let $\rho(y) = y_d - \zeta(y')$, so that
$\Omega \cap B(x_0, r_0) = \{ y \in B(x_0, r_0) : \rho(y) > 0 \}$. The following
hold provided every ball occurring in them lies in $B(x_0, r_0)$.
\begin{parts}[label=(\roman*)]
\item If $B(y, s) \subset \Omega$ and $t \geq 0$, then $B(y + t e_d, s) \subset \Omega$.
\item If $\rho(y) > 0$ and $s \leq \rho(y)/(1+L_0)$, then $B(y, s) \subset \Omega$.
\end{parts}
\end{lem}

\noindent Indeed, translation in the direction $e_d$ increases $\rho$, and $\rho$ is
$(1+L_0)$-Lipschitz.

\begin{proof}[Proof of Theorem~\ref{lem:chain}]
Let $T \in \mcT_h$, let $x_i, x_j$ be nodes of $T$, and let $M \in \mcP_i$, $M' \in \mcP_j$.
These elements are free, and $\operatorname{dist}(x_i, M), \operatorname{dist}(x_j, M') \leq
C_A h_{\max}$ by \eqref{eq:anchorinterior}, and trivially if the node is free. Let $D$ and $D'$ be deep elements joined to $M$
and $M'$ by at most $N+1$ free elements, and $x \in D$, $x' \in D'$ points at distance at least $2h_{\max}$ from
$\partial\Omega$. A chain of $J$ elements sharing vertices has diameter at most $J h_{\max}$,
so
\begin{equation}\label{eq:chain-ab}
|x - x'| \leq |x - x_i| + |x_i - x_j| + |x_j - x'| \leq \varrho \, h_{\max}, \qquad
\varrho = 2C_A + 2N + 3 .
\end{equation}
It remains to join $D$ to $D'$ by at most $C(\varrho)$ deep elements, consecutive elements sharing
a vertex; the three chains then give Assumption~\ref{ass:chain} with $N_0 = 2(N+1) + C(\varrho)$.

For this it suffices to find a path $\Gamma \subset \Omega$ from $x$ to $x'$, of length at most
$C \varrho \, h_{\max}$, such that
\begin{equation}\label{eq:chain-path}
\operatorname{dist}(z, \partial\Omega) \geq 2h_{\max}, \qquad z \in \Gamma .
\end{equation}
Indeed, every element meeting $\Gamma$ is then deep, hence free, and by \eqref{eq:S4} at most
$C(\varrho)$ elements meet $\Gamma$ and a chain among them joins $D$ to $D'$.

If $\operatorname{dist}(x, \partial\Omega) \geq (\varrho+2) h_{\max}$, the segment $\Gamma = [x,x']$
satisfies \eqref{eq:chain-path} by \eqref{eq:chain-ab} and the triangle inequality, and it lies
in $\Omega$, being connected, containing $x$ and not meeting $\partial\Omega$. Otherwise let
$x_0 \in \partial\Omega$ be a nearest point to $x$, and take the chart at $x_0$, with $\rho$ as
in Lemma~\ref{lem:chart}. Let $s = (1+L) (\varrho+2) h_{\max}$ and
\[
\Gamma = [x, x + s e_d] \cup [x + s e_d, x' + s e_d] \cup [x' + s e_d, x'] .
\]
Since $|x - x_0| < (\varrho+2) h_{\max}$, every point of $\Gamma$ lies within $C \varrho \, h_{\max}$ of
$x_0$, so for $h_{\max}$ small enough all balls below lie in $B(x_0, r)$. On the
vertical segments, \eqref{eq:chain-path} follows from Lemma~\ref{lem:chart}(i) applied to
$B(x, 2h_{\max})$ and $B(x', 2h_{\max})$. A point of the middle segment is $z = w + s e_d$ with
$w \in [x, x']$, and since $\rho(x) > 0$, $\rho$ is $(1+L_0)$-Lipschitz with $L_0 \leq L$, and $|w - x| \leq \varrho h_{\max}$ by
\eqref{eq:chain-ab},
\[
\rho(z) = \rho(w) + s \geq \rho(x) - (1+L) \varrho h_{\max} + s > 2 (1+L) h_{\max} ,
\]
so that $B(z, 2h_{\max}) \subset \Omega$ by Lemma~\ref{lem:chart}(ii). This proves \eqref{eq:chain-path},
and the theorem follows from \eqref{eq:chain-ab} and the counting above.
\end{proof}

\begin{proof}[Proof of Theorem~\ref{thm:nodetached}]
Let $N = \lceil \kappa\sigma \rceil$ and $T \in \mcT_h \setminus \mcE_h^0$; we show that $T$ is
joined to a deep element by a chain of at most $N + 1$ free elements.
If $T$ is uncut, let $x$ be the centre of its inscribed ball, so that
$\delta = \operatorname{dist}(x, \partial\Omega) \geq h_T/\sigma$. If $T$ is cut, in the chart of
Lemma~\ref{lem:chart} at a point of $T \cap \partial\Omega$, the points of
$T$ within distance $c\,h_T$ of $\partial\Omega$ form a set of measure at most
$C c\, h_T^d$, and $T$ is $\theta$-fat, so there is $x \in T \cap \Omega$ with
$\delta = \operatorname{dist}(x, \partial\Omega) \geq c_\theta h_T$, where $c_\theta > 0$
depends only on $d$, $\sigma$, $\theta$ and $\Omega$; we may take $c_\theta \leq 1/\sigma$,
so that $\delta \geq c_\theta h_T$ in both cases. If $\delta \geq 2h_{\max}$, $T$ is deep.
Otherwise let $x_0 \in \partial\Omega$ be a nearest point of $x$,
$u = (x - x_0)/\delta$ and $B_s = B(x_0 + r_s u, r_s)$, which lies in $\Omega$ by
Definition~\ref{def:ballcond}, so that expanding $|y - x_0 - r_s u|^2$ gives
\begin{equation}\label{eq:nd-ball}
(y - x_0)\cdot u - \frac{|y - x_0|^2}{2r_s} \leq \operatorname{dist}(y, \partial\Omega) ,
\end{equation}
when the left-hand side is positive, that is, for $y \in B_s$, and for
$h_{\max} \leq c_\theta r_s/(\kappa(N+3)^2)$ the quadratic term is at most $\delta/2$ when
$|y - x_0| \leq (N+3)h_{\max}$.

We now move from vertex to vertex in the direction $u$: let $M_0 = T$, $z_0$ a vertex
of $T$ at which $(y - x_0)\cdot u$ is maximal. Given a vertex $z_l$, let $M_{l+1}$ be an element
containing $z_l + t u$ for small $t > 0$. Then $u$ is a non-negative
combination of the edges $w - z_l$ of $M_{l+1}$, and these have pairwise non-negative inner
products since the mesh is non-obtuse, so $(w - z_l)\cdot u \geq 0$ for every vertex
$w$ of $M_{l+1}$. As $M_{l+1}$ contains a ball of radius $h_{M_{l+1}}/\sigma \geq
h_{\max}/(\kappa\sigma)$, some vertex $z_{l+1}$ has $(z_{l+1} - z_l)\cdot u \geq
2h_{\max}/(\kappa\sigma)$. By induction from $l = 0$, where $(z_0 - x_0)\cdot u \geq \delta$ as $x$
is a convex combination of the vertices of $T$ and $|z_0 - x_0| < 3h_{\max}$ as $\delta < 2h_{\max}$,
$(z_l - x_0)\cdot u \geq \delta + 2l h_{\max}/(\kappa\sigma)$ and $|z_l - x_0| \leq (l+3)h_{\max}$, so by \eqref{eq:nd-ball}
the vertices of $M_1, \dots, M_N$ lie in $B_s$, hence so do these elements, and they
are uncut. Finally
$\operatorname{dist}(z_N, \partial\Omega) \geq \delta/2 + 2N h_{\max}/(\kappa\sigma) > 2h_{\max}$,
so $M_N$ is deep, and $M_0, \dots, M_N$ is the required chain, its elements being uncut,
hence free. The elements of $\mcE_h^0$ are cut, hence in the band, so the free elements reach the deep elements in
$N$ steps, and Theorem~\ref{lem:chain} gives Assumption~\ref{ass:chain}.
\end{proof}

We now give the example on a polygon referred to in Section~\ref{sec:chain}.

\begin{example}[{\bf Wedge}]\label{prob:wedge}
$\Omega$ is the wedge $24|x| < y < 1$. Figure~\ref{fig:wedge} shows two meshes of $\Omega$ near the apex, for $\theta = 1$ and for $\theta = \tfrac13$. In each of them, with the $\theta$-lean elements constrained, the orange elements are enclosed, and each outlined element is constrained and has a free node in an enclosed element and a free node in a free element that is not enclosed. For $\theta = 1$ this is seen in the figure: the two orange elements are uncut and share a vertex with each other and otherwise only with cut elements. For $\theta = \tfrac13$, the orange element has $0.49$ of its area in $\Omega$, the two outlined elements $0.31$ and $0.23$ of theirs, and every other element with a vertex in common with the orange one at most $0.24$. The left mesh is the lattice of squares of side $h = 4^{-m}$, $m \geq 4$, with sides of slopes $\tfrac34$ and $-\tfrac43$ and a vertex at $(0, \tfrac{44}{5} h)$, each square split along its diagonal of direction $(1, 7)$, a non-obtuse mesh; the right mesh coincides with it away from the apex: the vertex at $(-\tfrac35, \tfrac{23}{5})h$ is moved to $(-\tfrac85, \tfrac{23}{5})h$, and vertices outside $\Omega$ near it so that the mesh stays conforming; its active mesh is non-obtuse. Both are the same in units of $h$ for every $h$, and the sides of the wedge are invariant under scaling about the apex, so the above holds for every $h$.
\end{example}

\begin{prop}[{\bf \ref{ass:chain} fails on a polygon}]\label{ex:polygon}
Let $\Omega$ and the mesh be those of Example~\ref{prob:wedge}, for either of the two meshes, and let the $\theta$-lean elements be constrained. Then Assumption~\ref{ass:chain} fails, for every reading map. Moreover, with
$u = 1$ on the enclosed elements and $u = 0$ on the other free elements, $\nabla E_h u = 0$ on $\Omega_h^{\mcF}$ and
$\| \nabla E_h u \|_{\Omega_h}$ is bounded below independently of $h$.
\end{prop}

\begin{proof}
Let $B$ be an outlined element, with a free node $x_i$ in an enclosed element and a free node $x_j$ in a free element $M'$ that is not enclosed. The enclosed elements share vertices only with each other and with constrained elements, so $\mcP_i$ consists of enclosed elements, while $M' \in \mcP_j$. Since $M'$ is joined to a deep element by a chain of free elements, a chain of free elements from an enclosed element to $M'$ would join the enclosed element to a deep element; hence there is no such chain, and Assumption~\ref{ass:chain} fails for every reading map. Let $u$ be as in the
proposition; it is well defined since the enclosed elements share no node with the other free elements. Every node of a free element is free, so $E_h u = u$ on $\Omega_h^{\mcF}$, where $\nabla u = 0$. On $B$,
$E_h u$ is one at $x_i$ and zero at $x_j$, so by equivalence of norms on the polynomials of fixed degree modulo
constants, and since $\| \nabla \cdot \|$ is invariant under scaling in two dimensions and $B$ is the same in units of $h$ for every $h$,
$\| \nabla E_h u \|_{\Omega_h} \geq \| \nabla E_h u \|_{B} \geq c > 0$ with $c$ independent of $h$.
\end{proof}

Meshes with enclosed elements can be constructed for every $\theta \in (0,1)$, with shape-regularity constants depending on $\theta$; we shall not dwell on the details.

\section{Proof of Lemma~\ref{lem:readingmap}}\label{app:readingmap}

\begin{proof}
We first note that $\operatorname{dist}(x_i, \partial\Omega) < 2h_{\max}$ for a constrained node
$x_i$ of either field, since no deep element is constrained (Definition~\ref{def:methods}), so
that the elements of $\mcT_{h,i}$, all constrained, lie in the band. Let $x_0 \in \partial\Omega$
be a nearest point to $x_i$, and take the chart at $x_0$, with $\rho$ as in
Lemma~\ref{lem:chart}. All points and balls below lie within $C h_{\max}$ of
$x_0$, with $C$ depending only on $d$ and $\Omega$, hence in $B(x_0, r)$ for $h_0$ small enough.

Consider first the element reading. The point $x_0 + 2(1+L) h_{\max} e_d$ has
$\rho = 2(1+L) h_{\max}$, so the ball of radius $2h_{\max}$ about it lies in $\Omega$ by
Lemma~\ref{lem:chart}(ii), and an element $K$ containing it is deep, hence free. Hence $K_i$ exists, and by quasi-uniformity
\begin{align*}
\operatorname{dist}(x_i, K_i) \leq \operatorname{dist}(x_i, K)
&\leq |x_i - x_0| + 2(1+L) h_{\max} \\
&< 2(2 + L) h_{\max} \leq 2(2 + L) \kappa \, h_{K_i} .
\end{align*}
Quasi-uniformity also gives $\kappa^{-1} h_T \leq h_{K_i} \leq \kappa h_T$, so that
\eqref{eq:anchorinterior} holds with $\mcP_i = \{ K_i \}$ and $C_A = 2(2+L)\kappa$.
Clearly, $\ell_i(v) = (v|_{K_i})^e(x_i)$ satisfies the two conditions of Definition~\ref{def:Eh}, and
by \eqref{eq:S2} with $R = C_A$, since $\| v \|_{K_i} \leq C h_{K_i}^{d/2} \| v \|_{L^\infty(K_i)}$,
we have $|\ell_i(v)| \leq C \| v \|_{L^\infty(K_i)}$.

Next, we consider the vertex reading, where $m = 2$. For $\nu \geq 0$, let $\mcP_i^\nu$ be
the free elements within
$\nu$ layers of $x_i$, $Y^\nu$ their vertices, and $A_i^\nu$ the matrix of the fit, with the
rows $\big( ((y - x_i)/h_i)^\alpha \big)_{|\alpha| \leq 2}$, $y \in Y^\nu$. Since elements of
consecutive layers share a face and have diameter at most $h_{\max}$, an element $M$ within $\nu$ layers satisfies
$\operatorname{dist}(x_i, M) \leq \nu h_{\max}$, its vertices lie within $(\nu + 1) h_{\max}$ of $x_i$, and by \eqref{eq:S3} and quasi-uniformity
$\# \mcP_i^\nu \leq C(\nu)$.

Let $C_*$ be the smallest constant such that
$\sup_{B(0,2)} |\nabla p| \leq C_* \sup_{B(0,1)} |p|$ for $p \in P_2$, and let
$R_0 = \max \{ 1, 2C_* \}$, $a = R_0 h_{\max}$, $s = (1+L) (R_0 + 3) h_{\max}$,
$c_i = x_0 + s e_d$ and $B_i = B(c_i, a)$. Since $\rho(c_i) = s$, Lemma~\ref{lem:chart}(ii) gives
$B(c_i, a + 3h_{\max}) \subset \Omega$. An element $M$ meeting $B_i$ lies in
$\overline B(c_i, a + h_{\max})$, so that $\operatorname{dist}(z, \partial\Omega) \geq 2h_{\max}$
for $z \in M$, and $M$, which meets $\Omega$, is deep, hence free.

We shall show that such an $M$ lies within $\nu_*$ layers of $x_i$, with $\nu_*$ depending only
on $d$, $\sigma$, $\kappa$ and $\Omega$. Let $T_0 \in \mcT_{h,i}$, and, since $T_0$ meets the open set
$\Omega$, choose $z_0 \in \operatorname{int} T_0 \cap \Omega$ and
$z_1 \in \operatorname{int} M \cap B_i$. The polygonal path through $z_0$, $z_0 + s e_d$, $c_i$
and $z_1$ lies in $\Omega$: its first segment by Lemma~\ref{lem:chart}(i), applied to a ball about $z_0$ in
$\Omega$; its second in $B(z_0 + s e_d, s/(1+L)) \subset \Omega$ by Lemma~\ref{lem:chart}(ii), since
$\rho(z_0 + s e_d) > s$ and $|z_0 - x_0| \leq |z_0 - x_i| + |x_i - x_0| < 3h_{\max} < s/(1+L)$;
and its third in $B_i$. Thickening the path slightly, we obtain an open connected set $U \subset \Omega$ of diameter at
most $C h_{\max}$ containing $z_0$ and $z_1$. Two elements that meet without sharing a face meet
in a set of dimension at most $d-2$, and $U$ stays connected when these finitely many sets are
removed. The remainder is covered by the closed elements meeting it, at most $C$ by
\eqref{eq:S4}, and two of these that meet in it share a face. Hence $T_0$ and $M$ are joined by a
chain in $\mcT_h$ of at most $C$ elements, consecutive elements sharing a face, a number $\nu_*$
of the stated dependence. By induction, the $l$-th element of the chain lies within $l$
layers of $x_i$, so that $M \in \mcP_i^{\nu_*}$.

It remains to bound the weights of the fit over $\nu_*$ layers. By scaling,
$\sup_{B(c_i, 2a)} |\nabla p| \leq (C_*/a) \sup_{B_i} |p|$ for $p \in P_2$. For $x \in B_i$ let
$y$ be a vertex of an element containing $x$; then $|x - y| \leq h_{\max} \leq a$, so that
$[x, y] \subset B(c_i, 2a)$, and by the mean value theorem
$|p(x)| \leq |p(y)| + \tfrac12 \sup_{B_i} |p|$, since $h_{\max} C_*/a \leq \tfrac12$. Taking the
supremum over $x \in B_i$, and noting that $y \in Y^{\nu_*}$, we obtain
\begin{equation}\label{eq:rm-ball}
\sup_{B_i} |p| \leq 2 \max_{y \in Y^{\nu_*}} |p(y)|, \qquad p \in P_2 .
\end{equation}
Let $p = \sum_{|\alpha| \leq 2} c'_\alpha \big( (\cdot - x_i)/h_i \big)^\alpha$. In the variable
$\xi = (x - x_i)/h_i$, the ball $B_i$ becomes a ball of radius at least $R_0$ about a point
$\hat c$ with $|\hat c| \leq R_1 = \kappa ((1+L) (R_0 + 3) + 2)$, since
$|c_i - x_i| < s + 2h_{\max}$ and $h_{\max} \leq \kappa h_i$. By equivalence of norms on $P_2$,
and by scaling from $B(\hat c, R_0)$ to $B(\hat c, R_1 + 1) \supset B(0,1)$, we find that
$|c'|_2 \leq C \sup_{B_i} |p|$, with $C$ depending only on $d$, $R_1$ and $R_0$, and not on
$\hat c$, since translations and dilations map $P_2$ onto itself. With
\eqref{eq:rm-ball} this gives $|c'|_2 \leq 2C |A_i^{\nu_*} c'|_2$. Thus
$A_i^{\nu_*}$ has full column rank and $\| (A_i^{\nu_*})^+ \|_2 \leq 2C$. As the monomials are
centred at $x_i$, the value at $x_i$ of the fit over $\nu$ layers is its constant coefficient
$e_0^{\mathsf T} (A_i^\nu)^+ (v(y))_{y \in Y^\nu}$ if $A_i^\nu$ has full column rank, so that
the coefficients of the values $v(y)$ form the vector $((A_i^\nu)^+)^{\mathsf T} e_0$. Hence, by Cauchy--Schwarz'
inequality and the bound on $\# \mcP_i^{\nu_*}$,
$\Lambda_{\nu_*} \leq (\# Y^{\nu_*})^{1/2} \, |((A_i^{\nu_*})^+)^{\mathsf T} e_0|_2 \leq C(\nu_*)$,
and since $\delta_{\nu_*} \leq (\nu_* + 1) h_{\max} \leq \kappa (\nu_* + 1) h_i$,
\begin{equation}\label{eq:rm-star}
\Lambda_{\nu_*} (h_i + \delta_{\nu_*})^3 \leq C_U h_i^3 ,
\end{equation}
with $C_U$ depending only on $d$, $\sigma$, $\kappa$ and $\Omega$.

Finally, $\Lambda_\nu (h_i + \delta_\nu)^3$ depends on $\nu$ only through
$\mcP_i^\nu \subset \mcT_h$, so that it takes finitely many values, one of them finite by
\eqref{eq:rm-star}; hence $\nu_i$ exists, and $\Lambda_{\nu_i} (h_i + \delta_{\nu_i})^3 \leq C_U h_i^3$.
Let $\mcP_i = \mcP_i^{\nu_i}$ and $A_i = A_i^{\nu_i}$. As $\Lambda_{\nu_i} < \infty$, $A_i$ has
full column rank. The first condition of Definition~\ref{def:Eh} holds by construction, and the second
since $A_i^+ A_i = I$ for a matrix of full column rank. By the second with $p = 1$, the coefficients of
$\ell_i$ sum to $1$, so that $\Lambda_{\nu_i} \geq 1$. Hence $\Lambda_{\nu_i} \leq C_U$ and, for
$M \in \mcP_i$ and $T \in \mcT_{h,i}$, $\operatorname{dist}(x_i, M) \leq \delta_{\nu_i}
\leq C_U^{1/3} h_i \leq \kappa C_U^{1/3} h_M$, while $\kappa^{-1} h_T \leq h_M \leq \kappa h_T$
by quasi-uniformity. Since $\ell_i(v)$ is a linear combination of the values $v(y)$,
$y \in Y^{\nu_i}$, whose coefficients have absolute sum $\Lambda_{\nu_i}$,
\[
|\ell_i(v)| \leq \Lambda_{\nu_i} \max_{y \in Y^{\nu_i}} |v(y)|
\leq C_U \max_{M \in \mcP_i} \| v \|_{L^\infty(M)} .
\]
This is Assumption~\ref{ass:local} for the vertex reading, with $C_A = \kappa C_U^{1/3}$, and
together with the bounds for the element reading above it proves the lemma.
\end{proof}

\end{appendices}

\clearpage

\end{document}